\documentclass[11pt,reqno,a4paper]{amsart}
\usepackage[
    a4paper,
    top=2.5cm,
    bottom=2.5cm,
    left=2.5cm,
    right=2.5cm
]{geometry}
\usepackage{indentfirst, amssymb,amsmath,amsthm, mathrsfs,cite,graphicx,float}

\usepackage{tikz}
\usepackage{float}
\newtheorem*{theoA}{Theorem A}
\newtheorem*{theoB}{Theorem B}
\newtheorem*{theoC}{Theorem C}
\newtheorem*{theoD}{Theorem D}

\newtheorem{thm}{Theorem}[section]
\newtheorem{lem}{Lemma}[section]

\newtheorem{rem}{Remark}[section]

\newtheorem{defi}{Definition}[section]

\newtheorem{open problem}{Open problem}[section]

\newcommand{\be}{\begin{equation}}
\newcommand{\ee}{\end{equation}}
\newcommand{\bs}{\begin{small}}
\newcommand{\es}{\end{small}}
\newcommand{\beas}{\begin{eqnarray*}}
\newcommand{\eeas}{\end{eqnarray*}}
\newcommand{\bea}{\begin{eqnarray}}
\newcommand{\eea}{\end{eqnarray}}
\renewcommand{\epsilon}{\varepsilon}
\numberwithin{equation}{section}
\newcommand{\norm}[1]{\left\Vert#1\right\Vert}
\newcommand{\Bp}{B_{\ell_p^n}}
\newcommand{\Bq}{B_{\ell_q^n}}
\newcommand{\Bi}{B_{\ell_\infty^n}}
\newcommand{\abs}[1]{\left\lvert#1\right\rvert}

\begin{document}
\title[Sharp asymptotic orders of powered Bohr radii]{Sharp asymptotic orders of powered Bohr radii for Banach space valued holomorphic functions}
\author[V. Allu and R. Biswas]{Vasudevarao Allu and Raju Biswas}
\date{}
\address{Vasudevarao Allu, Department of Mathematics, School of Basic Sciences, Indian Institute of Technology Bhubaneswar, Bhubaneswar-752050, Odisha, India.}
\email{avrao@iitbbs.ac.in}
\address{Raju Biswas, Department of Mathematics, Raiganj University, Raiganj, West Bengal-733134, India.}
\email{rajubiswasjanu02@gmail.com}
\let\thefootnote\relax
\begin{abstract}
 In this paper, we investigate multidimensional Bohr radii for bounded holomorphic functions defined on the unit balls of finite-dimensional Minkowski sequence spaces with 
values in finite-dimensional complex Banach spaces. We establish the sharp asymptotic orders of the $\lambda_s$-arithmetic, $\lambda_s$-Bohr, and $\lambda_s$-mixed Bohr radii 
as the number of variables tends to infinity. Our results for the arithmetic and Bohr radii sharpen previously established bounds in the powered setting. For the mixed Bohr radius, 
we identify the precise parameter ranges in which it admits a positive lower bound independent of the number of variables and determine its asymptotic rate of decay in the 
remaining cases. These results provide a better understanding of how the multidimensional Bohr radii depend on the different parameters and the number of variables.
\end{abstract}
\maketitle
\section{Introduction}
 In the early years of the twentieth century, Harald Bohr \cite{B1914} made a significant contribution to the development of a general theory of Dirichlet series of the form:
\bea\label{b1}
	D(s):=\sum_{n\geq 1} a_n n^{-s},
\eea
where $a_n\in \Bbb{C}$ and $s=\sigma +it$ is a complex variable. Every Dirichlet series of the form \eqref{b1} can be viewed as a sequence of functions 
$\left(\sum_{n=1}^k a_n n^{-s}\right)_{k\in\Bbb{N}}$ on the complex plane and the series \eqref{b1} converges on half-planes of the form $\{s\in \Bbb{C}: \mbox{Re}(s)>\sigma, \,\sigma\in\Bbb{R}\}$. It is well-known 
that the width of the largest possible strip on which the Dirichlet series \eqref{b1} converges but does not converge absolutely or uniformly, respectively, is $1$. 
Bohr was interested in determining the largest width of the strips in the plane where a Dirichlet series may converge uniformly without converging absolutely. This problem is 
well-known as \textit{Bohr's absolute convergence problem} in the theory of Dirichlet series. To tackle this problem, Bohr discovered a connection between a Dirichlet series and a power series of infinitely many variables. 
Using the fundamental theorem of arithmetic, Bohr considered the prime decomposition of $n=p_1^{\alpha_1}\cdots p_k^{\alpha_k}$ for each $n\in \Bbb{N}$ and defined $z=(p^{-s}_{1}, \ldots, p^{-s}_{k})$, where $p_1<p_2<\cdots<p_k$ are prime numbers. Thus,
\beas
	D(s)=\sum_{n\geq 1}a_n(p^{-s}_{1})^{\alpha_1}\cdots (p^{-s}_{k})^{\alpha_k}=\sum a_n z^{\alpha_1}_{1}\cdots z^{\alpha_k}_k.
\eeas
This correspondence is known as the \textit{Bohr transform}. It connects Dirichlet series and power series, enabling the use of complex analysis techniques to address problems involving Dirichlet series.\\[2mm]
\indent The Bohr phenomenon has its origins in a question about power series. Bohr was studying a power series in one complex variable and sought to determine the values of 
$z\in\Bbb{D}$ for which the inequality $\sum_{n=0}^{\infty}|a_n z^n| \leq \sup_{z\in \Bbb{D}}\left|\sum_{n=0}^{\infty}a_n z^n\right|$ holds. Since this inequality is not 
valid throughout the unit disk $\Bbb{D}$, a natural question arises: what is the largest subdomain of $\Bbb{D}$ on which the inequality holds for every power series that is 
holomorphic and bounded in $\Bbb{D}$? This question led to the development of the Bohr phenomenon.
In 1914, Bohr \cite{B1914} proved the following result, which is well-known as the {\it Bohr's inequality}.
\begin{theoA}\cite{B1914}
	Let $f(z)= \sum_{n=0}^{\infty}a_n z^n$ be a holomorphic function in the unit disk $\Bbb{D}$ such that $\sup_{z\in \Bbb{D}}|f(z)|<\infty$. Then, we have
	\beas
		\sum_{n=0}^{\infty}|a_n|r^n \leq \sup_{z\in \Bbb{D}}|f(z)|\quad\mbox{for $|z|=r \leq 1/3$}.
	\eeas
	 The constant $1/3$, known as the Bohr radius, cannot be replaced by a larger constant.
\end{theoA}
\indent
Bohr's original result gave the radius $1/6$, but this was soon sharpened to the optimal value $1/3$ by M. Riesz, I. Schur, and N. Wiener, each working independently. Bohr's paper \cite{B1914} presents both his own proof and Wiener's proof. Two decades later, Bohnenblust and Hille \cite{BH1931} resolved Bohr's absolute convergence problem by proving that 
the maximum possible width of such a strip is $1/2$. In 1995, Dixon \cite{D1995} provided an application of Bohr's inequality in Banach algebras, which motivated many 
mathematicians to work in this direction. For an overview of some aspects of the work on Bohr's inequality, we refer to a survey by Abu-Muhanna {\it et al.} \cite{AAP2017}. Subsequently, several versions of the Bohr inequality in the planar case have been extensively studied
(see \cite{KP2019, LLP2021, ABM2026, LP2021,KPW2025, DLP2025} and the references therein). \\[2mm]
\indent In 1997, Boas and Khavinson \cite{BK1997} introduced  and studied the $n$-dimensional Bohr radius $K_n$ for holomorphic functions on the $n$-dimensional polydisk 
$\Bbb{D}^n$. After that the field became very active, several researchers like Aizenberg and his coauthor \cite{A2000,AAD2000,AAD2001}, Balasubramanian {\it et al.} \cite{BCQ2006}, Allu {\it et al.} \cite{AHP2026}, Boas \cite{B2000}, Bombieri and Bourgain \cite{BB2004}, Galicer {\it et al.} \cite{GMM2020}, Hamada {\it et al.} \cite{HHK2009}, Paulsen {\it et al.} \cite{PPS2002}, Popescu \cite{P2019}, Kumar and Manna \cite{KM2025}, Kumar and Ponnusamy \cite{KP2026} have paid much attention to this result to use it in different contexts of mathematics and generalized it.
\section{Preliminaries}
We use standard terminology and notions from classical Banach space theory (see \cite{LT1977,LT1979}). Let $\Bbb{D}=\{z\in\Bbb{C} :|z|<1\}$ be the open unit disk in the
complex plane $\Bbb{C}$. Throughout this paper, it has been assumed that every Banach space $X$ is complex and $X^*$ is its topological dual. We write $B_{X}$ for the open unit ball in $X$. We write $\ell^n_p$ for the Banach space of all $n$-tuples $z=(z_1, \ldots, z_n)\in \Bbb{C}^n$ endowed with the norm 
\beas
	\norm{z}_p:= \left(\sum_{i=1}^{n}|z_i|^p\right)^{\frac{1}{p}}\quad \mbox{for} \quad 1\leq p<\infty
\eeas
and $\norm{z}_{\infty}:= \max_{1\leq i\leq n}|z_i|$ for $p=\infty$. For $1\leq p\leq \infty$, the conjugate exponent $p'$ for $p$ is defined by $1/p+1/p'=1$. For $x\in X$, the absolute value of $x$ is defined by $|x|=x\vee (-x)$. A domain $\Omega \subseteq \mathbb{C}^n$ is 
said to be balanced if for every $z \in \Omega $ and every $\lambda \in \overline{\mathbb{D}}$, we have $\lambda z \in \Omega$. A Banach lattice is a Banach space $X$ which is a vector lattice with $|x|\leq |y|$ implies $\norm{x}\leq \norm{y}$ for all $x,y\in X$. A Banach lattice is said to be $r$-concave, where $1\leq r<\infty$, if there is a constant $L>0$ such that 
\bea\label{b3}
	\left(\sum_{j=1}^{n}\norm{x_j}^r\right)^{1/r}\leq L \norm{\left(\sum_{j=1}^{n}|x_j|^r\right)^{1/r}}
\eea 
for every finite family of elements $x_1,\ldots, x_n\in X$. The best such constant satisfying \eqref{b3} is denoted by $M_r(X)$. For $2\leq r\leq \infty$, a Banach space $X$ is said to have cotype $r$, if there is a constant $C>0$ such that for every choice of finitely many vectors $x_1, \ldots, x_n\in X$, we have
\bea\label{b4}
	\left(\sum_{j=1}^{n}\norm{x_j}^r\right)^{1/r} \leq C \left(\int_{0}^{1}\norm{\sum_{j=1}^{n}r_j(t)x_j}^2\, dt\right)^{1/2},
\eea
where $r_j$ is the $j$-th Rademacher function on $[0,1]$. Further, the best such constant $C$ satisfying \eqref{b4} is usually denoted by $C_r(X)$. We write 
\beas
	\text{Cot}(X):= \inf \left\{2\leq r\leq \infty: X \,\, \mbox{has cotype}\, r\right\}.
\eeas
Note that every Banach space has cotype $\infty$ and for $\text{Cot}(X)=\infty$, we denote $1/\text{Cot}(X)=0$. It is to be noted that the notions of concavity and cotype are 
closely related concepts in the context of Banach lattices. In fact, an $r$-concave Banach lattice with $r\geq 2$ is of cotype $r$. Conversely, each Banach lattice of cotype $2$ is 
$2$-concave. Furthermore, a Banach lattice of cotype $r>2$ is $t$-concave for all $t>r$.\\[2mm]
\indent Given $m,n\in \Bbb{N}$, we consider the following sets of indices:
\beas
	\mathcal{M}(m,n)&=&\left\{\mathbf{j}=(j_1,\ldots,j_m): 1\leq j_1,\ldots,j_m\leq n\right\}=\left\{1,2,\ldots,n\right\}^m,\\[2mm]
	\mathcal{J}(m,n)&=&\left\{\mathbf{j}\in \mathcal{M}(m,n): 1\leq j_1\leq \cdots\leq j_m\leq n\right\}\\[2mm]\text{and}\quad
	\Lambda(m,n)&=&\left\{\alpha=(\alpha_1,\ldots,\alpha_n)\in \Bbb{N}^n_{0}: |\alpha|:=\alpha_1+\cdots+\alpha_n=m\right\}.
\eeas
There is a one-to-one correspondence between the multi-index sets $\Lambda(m,n)$ and $\mathcal{J}(m,n)$. For each $\alpha=(\alpha_1,\ldots,\alpha_n)\in \Lambda(m,n)$, the associated index $\mathbf{j}_{\alpha}\in \mathcal{J}(m,n)$ is given by $$\mathbf{j}_{\alpha}=\left(1,\stackrel{\alpha_1}{\ldots},1, 2,\stackrel{\alpha_{2}}{\ldots}2, \ldots,n,\stackrel{\alpha_n}{\ldots},n\right).$$
Conversely, for each $\mathbf{j}:=(j_1,\ldots,j_m)\in \mathcal{J}(m,n)$ the associated index $\alpha:=(\alpha_1,\ldots,\alpha_n)\in \Lambda(m,n)$ is given by $\alpha_r=\left|\{k:j_k=r\}\right|$. 
For some fixed $\mathbf{j}:=(j_1,\ldots,j_m)\in \mathcal{J}(m,n)$, we define
 \beas [\mathbf{j}]=\left\{\mathbf{i}:=(i_1,\ldots,i_m)\in\Bbb{N}^m: (i_{\sigma(1)},\ldots,i_{\sigma(m)})=\mathbf{j}\quad\text{ for some permutation}\quad \sigma \in S_m \right\}\eeas
 and $|\mathbf{j}|=\text{card}[\mathbf{j}]$.
 We observe that
\begin{equation*}
	\mathcal{M}(m,n)=\cup_{\mathbf{j}\in \mathcal{J}(m,n)}[\mathbf{j}].
\end{equation*} 
Moreover, for each $\alpha\in \Lambda(m,n)$, we have
\beas
	\left|\mathbf{j}_{\alpha}\right|=\frac{m!}{\alpha!},\quad\text{where}\quad \mathbf{j}_{\alpha}=\left(1,\stackrel{\alpha_1}{\ldots},1, 2,\stackrel{\alpha_{2}}{\ldots}2, \ldots,n,\stackrel{\alpha_n}{\ldots},n\right)\quad\text{and}\quad \alpha!=\alpha_1!\cdots\alpha_n!.
\eeas
We consider the following notation from \cite{BDS2019}. Given a subset $\mathcal{J}\subset \mathcal{J}(m,n)$, we denote
\beas
	\mathcal{J}^*=\left\{\mathbf{j}\in \mathcal{J}(m-1,n): \,\mbox{there is}\,\,k\geq 1, (\mathbf{j},k)\in \mathcal{J}\right\}.
\eeas
We adopt the convention $\mathcal J(0,n):=\{()\}$, where $()$
denotes the empty tuple. For the zero multi-index
$\mathbf 0=(0,\ldots,0)$, we thus have $\mathbf j_{\mathbf 0}=()$.
The empty tuple has exactly one distinct permutation, namely itself.
Hence the formula
\beas |\mathbf j_\alpha|=\frac{m!}{\alpha!}\eeas
also holds for $m=0$, since $0!/(0!)^n=1$.
For $m\ge 1$, we may write
\beas
\mathcal J(m,n)=\left\{(\mathbf i,k):\mathbf i\in\mathcal J(m-1,n),\quad i_{m-1}\le k\le n\right\},
\eeas
where we set $i_0:=1$ when $\mathbf i=()$.
In particular, for $m=1$ this gives $\mathcal J(1,n)=\{(k):1\le k\le n\}$.
For $1\leq p\leq \infty$, let $\mathcal{P}(^m\ell^n_p,X)$ be the Banach space of all $m$-homogeneous polynomials $P:\ell^n_p\rightarrow X$ equipped with the norm 
\beas
	\norm{P}_{\mathcal{P}(^m\ell^n_p,X)}:=\sup_{z\in B_{\ell^n_{p}}}\norm{P(z)}_{X}.
\eeas
Using the multi-index notations, a polynomial $P\in \mathcal{P}(^m\ell^n_p,X)$ can be written as
\beas
	P(z)=\sum_{\alpha\in\Lambda(m,n)}c_{\alpha}z^{\alpha},
\eeas
where $c_{\alpha}\in X$ and $z^\alpha=z_1^{\alpha_1} \cdot z_2^{\alpha_2}\cdots z_n^{\alpha_n}$ (where $0^0$ is represented as $1$).
There is another way to write a polynomial $P\in \mathcal{P}(^m\ell^n_p,X)$ as 
\beas
	P(z)=\sum_{\mathbf{j}\in \mathcal{J}(m,n)} a_{\mathbf{j}}z_{\mathbf{j}},
\eeas
where $a_{\mathbf{j}}\in X$, $z_{\mathbf{j}}=z_{j_1} z_{j_2}\cdots z_{j_m}$. Note that $c_{\alpha}=a_{\mathbf{j}}$ with
$\mathbf{j}=\left(1,\stackrel{\alpha_1}{\ldots},1, 2,\stackrel{\alpha_{2}}{\ldots}2, \ldots,n,\stackrel{\alpha_n}{\ldots},n\right)$. If $f:B_{\ell^n_p}\rightarrow X$ is an $X$-valued holomorphic function, then we write $f(z)=\sum_{\alpha\in \Bbb{N}^n_{0}}c_{\alpha}(f)z^{\alpha}$ as the monomial series expansion of $f$, where $c_{\alpha}(f)=(\partial^{\alpha}f(0))/\alpha!$ is the $\alpha$-th coefficient of the monomial series expansion and we write $\norm{f}_{B_{\ell^n_{p}}}=\sup_{z\in B_{\ell^n_{p}}}\norm{f(z)}_{X}$.\\[2mm]
\indent A bounded linear operator $v:X\rightarrow Y$ between two Banach spaces $X$ and $Y$ is called $(p,q)$-summing, $1\leq p,q<\infty$, if there is a constant $C>0$ such that for each choice of finitely many vectors $x_1,\ldots,x_n\in X$, we have
\bea\label{b5}
	\left(\sum_{k=1}^{n}\norm{v(x_k)}^p\right)^{\frac{1}{p}}\leq C\sup_{x^*\in B_{X^*}}\left(\sum_{k=1}^{n}|x^*(x_k)|^q\right)^{\frac{1}{q}}.
\eea
The best such constant $C$ satisfying \eqref{b5} is denoted by $\pi_{p,q}(v)$. In particular, if $p=q$, we say that $v$ is $p$-summing and we write the best constant as $\pi_p(v)$.\\[2mm]
By a Banach sequence space we mean a linear subspace $X\subseteq\mathbb{C}^{\mathbb{N}}$ equipped with a complete norm $\|\cdot\|_X$ such that the canonical inclusions
\beas
	\ell_1\hookrightarrow X\hookrightarrow\ell_\infty
\eeas
are continuous. Equivalently, there exist constants $C_1,C_2>0$
such that
\beas
	\|x\|_X\leq C_1\|x\|_1 \quad\mbox{for }x\in\ell_1
	\quad\text{and}\quad
	\|x\|_\infty\leq C_2\|x\|_X \quad \mbox{for }x\in X.
\eeas
We also require that if $x\in\mathbb{C}^{\mathbb{N}}$, $y\in X$ and $|x_j|\leq |y_j|$ for every $j\in\mathbb{N}$, then $x\in X$
and $\|x\|_X\leq\|y\|_X$.
In particular, each coordinate functional $x\mapsto x_j$ is
continuous on $X$, since $|x_j|\leq\|x\|_\infty\leq C_2\|x\|_X$.
For a Banach sequence space $X$, we denote $H_\infty(B_X)$ to be the set of all bounded holomorphic functions $f$ on $B_X$ endowed with the norm $\norm{f}_{H_\infty(B_X)}:=\sup_{z\in B_X} |f(z)|$. The domain of monomial convergence of $H_\infty(B_X)$ is defined as 
\beas \text{dom}\;H_\infty(B_X)=\left\{z\in B_X : \sum_{m=0}^{\infty}\sum_{\substack{\alpha\in\mathbb{N}_0^{(\mathbb{N})}\\|\alpha|=m}}\abs{c_\alpha(f) z^\alpha}<\infty\quad\text{for every}\quad f\in H_\infty(B_X) \right\}.\eeas
The following crucial result of Defant {\it et al.} \cite[Theorem 5.1]{DMP2009}, specialized to $H_\infty(B_X)$, relates domains of convergence and multidimensional Bohr radii. We state it in a slightly reformulated but equivalent form. In $(iii)$ the constant is normalized as $\mu\geq 1$, and in $(iv)$ we use the equivalent infinite-dimensional formulation, which is the form produced by the proof.
\begin{theoB}\cite[Theorem 5.1]{DMP2009} 
Let $X$ and $Y$ be two Banach sequence spaces, and let $\mathcal{P}(^m X,\Bbb{C})$ be the Banach space of all $m$-homogeneous polynomials $P:X \rightarrow \Bbb{C}$ equipped with the norm $\norm{P}_{\mathcal{P}(^m X, \Bbb{C})}:=\sup_{z\in B_{X}}\abs{P(z)}$. Then the following are equivalent:
\begin{enumerate}
\item[(i)] $rB_Y\subseteq \text{dom}\;H_\infty(B_X)$ for some $r>0$.
\item[(ii)]  For every $z\in Y$ there is a $t > 0$ such that $tz\in  \text{dom}\;H_\infty(B_X)$.
\item[(iii)] There is an $0<r<1$ and a constant $\mu \geq 1$ such that for all $f\in H_\infty(B_X)$, we have 
\beas \sup_{z\in r B_Y}\,\sum_{m=0}^{\infty}\sum_{\substack{\alpha\in\mathbb{N}_0^{(\mathbb{N})}\\|\alpha|=m}}\abs{c_{\alpha}(f) z^{\alpha}}\leq \mu\sup_{z\in B_X}\abs{f(z)}.\eeas
\item[(iv)] There is a constant $D>0$ such that for all $m$ and all $P\in\mathcal{P}(^m X,\Bbb{C})$, we have 
\beas \sup_{z\in B_Y}\,\,\sum_{|\alpha|=m}\abs{c_{\alpha}(P) z^{\alpha}}\leq D^m \norm{P}_{\mathcal{P}(^m X, \Bbb{C})}.\eeas
\end{enumerate} 
\end{theoB} 
Furthermore, if $X=\ell_p$ with $p\geq 2$ and $1/2+1/p=1/q$, then due to a result of Defant {\it et al.} \cite[Example 4.9]{DMP2009}, we have 
\bea\label{d4} \ell_q\cap B_{\ell_p}\subseteq \text{dom}\;H_\infty(B_{\ell_p}).\eea
\noindent In this paper, we mainly focus on the unit ball 
\beas B_{\ell^n _p}:= \left\{z =(z_1, z_2,\ldots, z_n)\in \Bbb{C}^n:\norm{z}_{p}<1\right\}\eeas
of Minkowski sequence space $\ell^n_p$ $(1\leq p\leq \infty)$.\\[2mm]
\indent  
Recently, Allu and Biswas \cite{AB2026} introduced the following notion of multidimensional Bohr radius for holomorphic functions defined on $B_{\ell^n_p}$ $( 1\leq p\leq \infty)$ with values in a complex Banach space $X$.
\begin{defi}\label{Defi1}\cite{AB2026}
Let $1\leq p,q\leq \infty$, $1\leq s<\infty$, $n\in \Bbb{N}$, and let $v: X \rightarrow Y$ be a bounded linear operator between complex Banach spaces $X$ 
and $Y$ such that $\norm{v}\leq \lambda^{1/s}$. The $\lambda_{s}$-mixed Bohr radius of $v$, denoted by $K^s(B_{\ell^n_{p}},B_{\ell^n_{q}}, v,\lambda)$, is the supremum of all $r\geq 0$ such that the following inequality 
	\bea\label{a1}
		\sup_{z\in rB_{\ell^n_{q}}}\,\,\sum_{\alpha\in \Bbb{N}^n_{0}}\norm{v(c_{\alpha})z^{\alpha}}^{s}_{Y}\leq \lambda\sup_{z\in B_{\ell^n_{p}}}\norm{\sum_{\alpha\in \Bbb{N}^n_{0}}c_{\alpha}z^{\alpha}}^s_{X}
	\eea
holds for all holomorphic functions $f(z)=\sum_{\alpha\in \Bbb{N}^n_{0}}c_{\alpha}z^{\alpha}$ on $B_{\ell^n_{p}}$ with values in $X$. 
We write $K^s(B_{\ell^n_p}, B_{\ell^n_q},v)$ whenever $\lambda=1$. If $v$ is an identity operator on $X$, then we simply write $K^s(B_{\ell^n_p},B_{\ell^n_q},X,\lambda)$ and $K^s(B_{\ell^n_p},X,\lambda)$ whenever $p=q$. For $X=\Bbb{C}$, we write $K^s(B_{\ell^n_p},B_{\ell^n_q},\lambda)$ for $K^s(B_{\ell^n_p},B_{\ell^n_q},\Bbb{C},\lambda)$ and $K(B_{\ell^n_p},\lambda)$ whenever $p=q$ and $s=1$.
\end{defi}
Evidently, the inequality (\ref{a1}) holds trivially if $f$ is an unbounded holomorphic function on $B_{\ell^n_{p}}$. Thus, throughout the paper, we assume that the holomorphic 
function $f$ is bounded on $B_{\ell^n_{p}}$. Clearly, using the above notation, \textrm{Theorem A} reduces to $K(B_{\ell^1_p})=1/3$, where $\Bbb{D}=B_{\ell^1_p}$. 
Again, if $v$ is a null operator, then this supremum is $\infty$. 
Note that for two sequences of positive numbers $(a_n)$ and $(b_n)$, we write $a_n\prec b_n$ if there exists a
constant $\delta > 0$ such that $a_n\leq \delta b_n$ for every $n$, and $a_n\sim b_n$ whenever $a_n\prec b_n$ and $b_n\prec a_n$.
 In the classical sense, Bombieri and Bourgain \cite{B1962,BB2004} have studied the general Bohr radius $K(\Bbb{D},\lambda)$ whenever $\lambda\geq 1$. In fact, Bombieri and Bourgain \cite{B1962,BB2004} have derived the following exact value 
\beas
	K(B_{\ell^1_p},\lambda)=\frac{1}{3\lambda-2\sqrt{2(\lambda^2-1)}}\quad\text{for all}\quad 1\leq \lambda\leq \sqrt{2},
\eeas
and $K(B_{\ell^1_p},\lambda)\sim \sqrt{\lambda^2-1}/\lambda$ for $\lambda \rightarrow \infty$.\\[2mm] 
\indent The study of multi-dimensional Bohr radii regained attention through the research conducted by Dineen and Timoney \cite{DT1989}. Motivated by this work, Boas and Khavinson \cite{BK1997} showed that 
\beas \frac{1}{3\sqrt{n}}\leq K_n\leq 2\sqrt{\frac{\log n}{n}}\quad \text{for}\quad n\geq 2.\eeas
Later, Boas \cite{B2000} has established the bound of $K(B_{\ell^n_p})$ for arbitrary $p$ and also conjectured that {\it ``This logarithmic factor, an artifact of the proof, presumably 
should not really be present''}. For some time it was thought that the lower bound of $K_n$ could not be improved. In 2006, Defant and Frerick \cite{DF2006} disproved this 
conjecture by obtaining a logarithmic lower bound which is almost correct asymptotic estimate for the Bohr radius $K(B_{\ell^n_p})$ for $1\leq p\leq \infty$. 
Using the link between the multi-dimensional Bohr radii and local Banach space theory (see \cite{DGM2003}), Defant and Frerick \cite{DF2006} have proved that there is a 
constant $C>0$ such that for every $1\leq p\leq \infty$ and $n$, we have
 \beas
 	\frac{1}{C}\left(\frac{\log n}{n\log(\log n)}\right)^{1-\frac{1}{\min\{p,2\}}}\leq K(B_{\ell^n_p}).
 \eeas
 In view of results of Aizenberg \cite{A2000}, Boas and Khavinson \cite{BK1997}, Boas \cite{B2000}, Dineen and Timoney \cite{DT1989}, and Defant and Frerick \cite{DF2006}, there is a constant $C\geq1$ such that for all $1\leq p\leq \infty$ and all $n\in\Bbb{N}$, we have
 \beas
 	\frac{1}{C}\left(\frac{\log n}{n\log(\log n)}\right)^{1-\frac{1}{\min\{p,2\}}}\leq K(B_{\ell^n_p})\leq C\left(\frac{\log n}{n}\right)^{1-\frac{1}{\min\{p,2\}}}.
 \eeas
 Later, Defant and Frerick \cite{DF2011} made a significant improvement on the above result, showing that there exists a constant $C \geq 1$ such that for all $1\leq p\leq \infty$ and all $n\in\Bbb{N}$, we have
 \beas
 	\frac{1}{C}\left(\frac{\log n}{n}\right)^{1-\frac{1}{\min\{p,2\}}}\leq K(B_{\ell^n_p}).
 \eeas
The case $p=\infty$ was settled by Defant {\it et al.} \cite{DFOOS2011} and they showed that $K(B_{\ell^n_{\infty}})$ behaves asymptotically as $\sqrt{\log n/n}$ as a consequence of the fact that Bohnenblust-Hille inequality for homogeneous polynomials is hypercontractive. Furthermore, Bayart {\it et al.} \cite{BPS2014} proved that
 \beas
 	\lim_{n\rightarrow \infty}\frac{K(B_{\ell^n_{\infty}})}{\sqrt{\frac{\log n}{n}}}=1.
 \eeas
 The gap between the upper and lower bounds in all the aforementioned papers motivated many researchers to find the exact asymptotic order of $K(B_{\ell^n_p})$ for $1\leq p\leq \infty$. The Bohr radius has been studied extensively in several directions such as complex analysis \cite{BDS2019, DMP2009}, number theory \cite{BB2004, DFOOS2011} and operator algebra \cite{PPS2002}. In 2012, Defant {\it et al.}\cite{DMS2012} estimated the asymptotic behavior of $K(B_{\ell^n_{\infty}}, X,\lambda)$ for the finite and infinite dimensional Banach space $X$. Later, Galicer {\it et al.} \cite{GMM2020} determined the exact asymptotic growth of the mixed $(p,q)$-Bohr radius as $n\rightarrow\infty$ for every $1\leq p,q\leq\infty$. \\[2mm]
\noindent 
 As demonstrated by the scalar case, studying the $m$-homogeneous polynomial first is typically a beneficial approach for obtaining nontrivial estimates for Bohr radii. The following definition is the $m$-homogeneous analogue of Definition \ref{Defi1} for $m\in \Bbb{N}$.
\begin{defi}\label{Defi2}\cite{AB2026}
	Let $1\leq p,q\leq \infty$, $1\leq s<\infty$, $m,n \in \Bbb{N}$, and $v: X\rightarrow Y$ be a bounded operator in complex Banach spaces such that $\norm{v}\leq \lambda^{1/s}$. Then $K^s_m\left(B_{\ell^n_p},B_{\ell^n_q},v,\lambda\right)$ is defined to be the supremum of all $r\geq 0$ such that the following inequality 
	\beas
		\sup_{z\in rB_{\ell^n_{q}}}\ \sum_{\alpha \in\Lambda(m,n)}\norm{v(c_{\alpha})z^{\alpha}}^{s}_{Y}\leq \lambda\sup_{z\in B_{\ell^n_{p}}}\norm{\sum_{\alpha \in\Lambda(m,n)}c_{\alpha}z^{\alpha}}^s_{X}.
	\eeas
holds	for every $m$-homogeneous polynomial $P\in \mathcal{P}(^m\ell^n_p, X)$ with $P(z)=\sum_{\alpha \in\Lambda(m,n)}c_{\alpha}z^{\alpha}$. 
\end{defi}
\noindent The constant $K^s_m\left(B_{\ell^n_p},B_{\ell^n_q},v,\lambda\right)$ in Definition \ref{Defi2} can be rewritten as
\begin{small}\be\label{Defi3}
	K^s_m\left(B_{\ell^n_p},B_{\ell^n_q},v,\lambda\right)= \sup \left\{r> 0 : \sup_{z\in B_{\ell^n_{q}}}\ \sum_{\alpha \in\Lambda(m,n)}\norm{v(c_{\alpha})z^{\alpha}}^s_Y\leq \frac{\lambda}{r^{ms}}\norm{P}_{\mathcal{P}(^m\ell^n_p,X)}^s\,\forall\, P\in \mathcal{P}(^m\ell^n_p, X)\right\}.
\ee\end{small}
The powered versions of the Bohr radii $K^p(\Bbb{D})$ and $K^p(B_{\ell^n_{\infty}})$ for scalar-valued holomorphic functions were studied by Djakov and Ramanujan 
\cite{DR2000}. In 2004, B\'{e}n\'{e}teau {\it et al.} \cite{BDK2004} explored the analogous radii in the context of Hardy spaces. Apart from the scalar valued functions, Blasco 
\cite{B2017} has investigated the radius $K^p(\Bbb{D},X)$ for arbitrary complex Banach spaces. Recently, Das \cite{D2023,D2024} has obtained the exact asymptotic value of 
$K^p(B_{\ell^n_{\infty}})$ and investigated $p$-Bohr radius for Hardy space of $X$-valued holomorphic functions defined on complete Reinhardt domain. Recently, Allu and Pal 
\cite{AP2026} studied multidimensional Bohr radii for Banach space valued holomorphic functions and obtained sharp asymptotic estimates for bounded linear operators between complex Banach spaces in both finite and infinite dimensions. Their work provides a natural motivation for the present paper.\\[2mm]
Allu and Pal \cite{AP2026} have established the following lower estimate of the $\lambda$-Bohr radius for a finite-dimensional Banach space $X$.
\begin{theoC}  \cite[Theorem 3.4]{AP2026}
Let $1\leq s<\infty$, $1\leq p\leq \infty$, $\lambda>1$ and $X$ be a finite-dimensional complex Banach space. Then there exists a constant $B>0$ such that for each $n\in \mathbb{N}$, we have 
	\beas 
	K^s(\Bp,X,\lambda)\geq \left\{\begin{array}{ll}
		B\left(\frac{\lambda-1}{2\lambda-1}\right)^{1/s} \left(\dfrac{\log n}{n}\right)^{\frac{1}{s}\left(1-\frac{1}{p}\right)} & \mbox{for \, $p\leq r$},\\[5mm] 
		
		B\left(\frac{\lambda-1}{2\lambda-1}\right)^{1/s} n^{\left(\frac{1}{s}-1\right)\left(1-\frac{1}{p}\right)}\left(\dfrac{\log n}{n}\right)^{\frac{1}{s}\left(1-\frac{1}{p}\right)} & \mbox{for \, $r<p$},
	\end{array}\right.
	\eeas
	where $1/r=1-1/(sp')$ and $1/p+1/p'=1$.
\end{theoC}
\indent We now focus on the arithmetic Bohr radius for Banach space-valued holomorphic functions, which is another interesting multidimensional variant of Bohr radius. 
In fact, it has very close relationship with classical multidimensional Bohr radii. In order to study the domain of existence of the monomial expansion of holomorphic functions, as a 
technical tool, Defant {\it et al.} \cite{DMP2009} introduced the arithmetic Bohr radius for scalar-valued holomorphic functions. Later, it was studied independently by the same authors in \cite{DMP2008}. 
Recently, the study of arithmetic Bohr radius has been extended for vector-valued holomorphic functions (see \cite{AP2024}). Indeed, the authors \cite{AP2024} have introduced 
the following notion of arithmetic Bohr radius:
\begin{defi}\cite{AP2024}
	Let $1\leq s<\infty$, $\lambda\geq 1$, $1\leq p\leq \infty$ and $\mathcal{H}(B_{\ell^n_p},X)$ be the set of all holomorphic functions on $B_{\ell^n_p}$ into a complex Banach space $X$. Also, let $v: X\longrightarrow Y$ be a bounded linear operator between complex Banach spaces $X$ and $Y$ with $\norm{v}<\lambda^{1/s}$. Then, the $\lambda_{s}$-\textit{arithmetic Bohr radius} of $v$ is defined as 
	\beas
		A^s(\mathcal{H}(B_{\ell^n_p}, X), v, \lambda) := \sup \Bigg\{\frac{1}{n}\sum_{i=1}^{n}r_i , r\in \mathbb{R}^{n}_{\geq 0} : \sum_{\alpha \in \mathbb{N}^{n}_{0}}\norm{v(c_{\alpha})}^s r^{s\alpha} \leq \lambda \sup_{z\in B_{\ell^n_p}}\norm{f(z)}_X^s \\ \text{for all}\quad f\in \mathcal{H}(B_{\ell^n_p}, X)\Bigg\},
	\eeas
where $\mathbb{R}^n_{\geq 0}=\{r=(r_1,\ldots, r_n) \in \mathbb{R}^n: r_i\geq 0, 1\leq i\leq n\}$.  We write $A^s(B_{\ell^n_p},v,\lambda)$ for $A^s(\mathcal{H}(B_{\ell^n_p}, X), v, \lambda)$ whenever $\mathcal{H}(B_{\ell^n_p}, X)$ is the set of all bounded holomorphic functions defined on $B_{\ell^n_p}$ with values in $X$. If also $v$ is the identity operator on $X$, then write $A^s(B_{\ell^n_p},X,\lambda)$ for $A^s(B_{\ell^n_p},v,\lambda)$.
\end{defi}
\noindent Recently, Allu {\it et al.} \cite{AHP2026,AP2026} established the following estimates of the $\lambda_{s}$-arithmetic Bohr radius for a finite-dimensional Banach space $X$.
 \begin{theoD} \cite{AHP2026, AP2026} Let $1\leq s<\infty$, $1\leq p\leq \infty$, $\lambda\geq 1$ and $X$ be a finite-dimensional Banach space. Then there exist constant $C_1,C_2>0$ such that for every $n>1$, we have  
\beas
	&&A^s(B_{\ell^n_p},X,\lambda)\leq C_2\frac{(\log n)^{1-\frac{1}{\min\{p,2\}}}}{n^{\frac{1}{s}+\frac{1}{\max\{p,2\}}-\frac{1}{2}}}\\[2mm]\text{and}
	&&A^s(B_{\ell^n_p},X,\lambda)\geq \left\{\begin{array}{ll}
		C_1\left(\frac{\lambda-1}{2\lambda-1}\right)^{1/s} n^{-\frac{1}{p}} \left(\frac{\log n}{n}\right)^{1-\frac{1}{r}} & \mbox{for \, $p\leq r$},\\[5mm] 
		
		C_1\left(\frac{\lambda-1}{2\lambda-1}\right)^{1/s} n^{-\frac{1}{r}}\left(\frac{\log n}{n}\right)^{1-\frac{1}{r}} & \mbox{for \, $r<p$},
	\end{array}\right.
	\eeas
	where $1/r=1-1/(sp')$ and $1/p+1/p'=1$.
\end{theoD}
\indent The aim of this paper is to determine the sharp asymptotic orders of the $\lambda_s$-arithmetic, $\lambda_s$-Bohr and $\lambda_s$-mixed Bohr
radii of the identity operator between complex Banach spaces. \\[2mm] 
\noindent\textbf{Novelty and significance.}
In this paper, we study multidimensional Bohr radii for bounded
holomorphic functions on the unit balls of $\ell_p^n$ with values in
finite-dimensional complex Banach spaces. Our main contribution is the
determination of the sharp asymptotic orders of the
$\lambda_s$-arithmetic, $\lambda_s$-Bohr and $\lambda_s$-mixed Bohr
radii of the identity operator. The factor
$(\log n/n)^{1/\min\{s,p,2\}-1/\min\{p,2\}}$ is the exact order of the
$\lambda_s$-Bohr radius, and it also appears as the correction to the
geometric factor $n^{-1/p}$ in the arithmetic radius. The
$\lambda_s$-arithmetic estimate sharpens the earlier
Allu--Halder--Pal estimate \cite{AHP2026} in the powered setting. It
then supplies upper bounds for the $\lambda_s$-mixed Bohr radius in the
ranges where the radius decays. Together with the
lower bounds, this identifies precisely when the mixed radius
remains bounded below independently of $n$ and how its decay
depends on the source, evaluation, and summability exponents.
\section{Key Lemmas}
The following lemma provides a connection between Definitions \ref{Defi1} and \ref{Defi2}, which will be one of the most important tools to prove our main results in this paper.
\begin{lem}\label{lem1}\cite{AB2026}
	Let  $1\leq p,q\leq \infty$, $1\leq s<\infty$ and $v:X\rightarrow Y$ be a bounded operator between complex Banach spaces $X$ and $Y$ with $\norm{v}<\lambda^{1/s}$. Then, we have 
	\begin{enumerate}
		\item[(i)] $\left(\dfrac{\lambda-\norm{v}^s}{2\lambda-\norm{v}^s}\right)^{1/s}\inf\limits_{m\in \Bbb{N}}K^s_m(B_{\ell^n_p},B_{\ell^n_q}, v, \lambda)\leq 
		K^s(B_{\ell^n_p},B_{\ell^n_q}, v, \lambda)\leq \inf\limits_{m\in \Bbb{N}}K^s_m(B_{\ell^n_p},B_{\ell^n_q}, v, \lambda)$,\\[2mm]
		\item[(ii)] $\left(\dfrac{\lambda-\norm{v}^s}{\lambda-\norm{v}^s+1}\right)^{1/s}\inf\limits_{m\in\Bbb{N}}K^s_m(B_{\ell^n_p},B_{\ell^n_q}, v)\leq 
		K^s(B_{\ell^n_p},B_{\ell^n_q}, v, \lambda)$\\[2mm]
 and $K^s(B_{\ell^n_p},B_{\ell^n_q}, v, \lambda)\leq \max\left\{1,\lambda^{1/s}\right\} \inf\limits_{m\in \Bbb{N}}K^s_m(B_{\ell^n_p},B_{\ell^n_q}, v)$	\end{enumerate}
\end{lem}
\noindent The following lemma of Bayart {\it et al.} \cite{BDS2019} is a key tool to prove the main results. For a $m$-homogeneous polynomial $P\in \mathcal{P}(^m\ell^n_p, \Bbb{C})$ $(1\leq p\leq \infty)$, it provides $\ell_{p'}$-summability of certain coefficients of $P$ in terms of its supremum norm on $\Bp$.
\begin{lem}\cite[Lemma 3.5]{BDS2019}\label{lem4}
	Let $1\leq p\leq \infty$ and $P\in\mathcal{P}(^m\ell^n_p, \Bbb{C})$. Then for any $\mathbf{j}\in \mathcal{J}(m-1, n)$, we have
	\beas
		\left(\sum_{k=j_{m-1}}^{n}|c_{(\mathbf{j},k)}(P)|^{p'}\right)^{1/p'}\leq me^{1+\frac{m-1}{p}}|\mathbf{j}|^{1/p}\norm{P}_{\mathcal{P}(^m\ell^n_p, \Bbb{C})},
	\eeas
	where $1/p+1/p'=1$ and $\norm{P}_{\mathcal{P}(^m\ell^n_p, \Bbb{C})}=\sup_{z\in B_{\ell^n_p}}|P(z)|$.
\end{lem}
The following lemma provides an important relation between the mixed and arithmetic Bohr radius of $X$.
\begin{lem}\label{lem5}
Let $1\leq p,q\leq \infty$, $1\leq s<\infty$ and $v:X\rightarrow Y$ be a bounded operator between complex Banach spaces $X$ and $Y$ with $\norm{v}<\lambda^{1/s}$. For every $n$, we have 
\beas A^s(B_{\ell^n_p},v,\lambda)\geq \frac{K^s(B_{\ell^n_p},B_{\ell^n_q}, v, \lambda)}{n^{1/q}}.\eeas
\end{lem}
\begin{proof}
For $z\in B_{\ell_q^n}$, in view of H\"older's inequality, we have 
\beas  \norm{z}_1=\sum_{j=1}^n |z_j|\leq  \left(\sum_{j=1}^n |z_j|^q\right)^{1/q}\left(\sum_{j=1}^n 1\right)^{1-1/q}= n^{1-1/q}\norm{z}_q<n^{1-1/q}.
\eeas
Thus, $\sup_{z\in B_{\ell_q^n}}\norm{z}_1\leq n^{1-1/q}$.
For the reverse inequality, let $z_t=t n^{-1/q}(1,\ldots,1)$, where $0<t<1$. Then, we have $\norm{z_t}_q=t<1$ and $\sup_{z\in B_{\ell_q^n}}\norm{z}_1\geq \norm{z_t}_1=t n^{1-1/q}$. Letting $t\to1^{-}$, we obtain
$\sup_{z\in B_{\ell_q^n}}\norm{z}_1=n^{1-1/q}$.
For any $0<\delta <K^s(B_{\ell^n_p},B_{\ell^n_q}, v, \lambda)$, we can find a $x=(x_1, \ldots,x_n)\in B_{\ell^n_q}$ such that $n^{1-1/q}-\delta\leq \norm{x}_1$. Let $t=K^s(B_{\ell^n_p},B_{\ell^n_q}, v, \lambda)-\delta>0$ and $r=t|x|=(t|x_1|, \ldots, t|x_n|)$. Since $tx\in tB_{\ell^n_q}$ and $t<K^s(B_{\ell^n_p},B_{\ell^n_q}, v, \lambda)$,  we have 
\beas \sum_{\alpha \in \mathbb{N}^{n}_{0}}\norm{v(c_{\alpha})}^s r^{s\alpha}=\sum_{\alpha \in \mathbb{N}^{n}_{0}}\norm{v(c_{\alpha}) t^{|\alpha|} x^{\alpha}}^s \leq \sup_{z\in tB_{\ell^n_q}} \,\sum_{\alpha \in \mathbb{N}^{n}_{0}}\norm{v(c_{\alpha}) z^{\alpha}}^s \leq \lambda \sup_{z\in B_{\ell^n_p}}\norm{\sum_{\alpha \in \mathbb{N}^{n}_{0}} c_\alpha z^\alpha}^s.\eeas
Therefore, we have 
\beas A^s(B_{\ell^n_p},v,\lambda)\geq \frac{1}{n}\sum_{i=1}^n r_i=\frac{K^s(B_{\ell^n_p},B_{\ell^n_q}, v, \lambda)-\delta}{n}\norm{x}_1\geq \frac{K^s(B_{\ell^n_p},B_{\ell^n_q}, v, \lambda)-\delta}{n}\left(n^{1-1/q}-\delta\right),\eeas
which holds for all $\delta>0$. Hence, we obtain 
\beas A^s(B_{\ell^n_p},v,\lambda)\geq \frac{K^s(B_{\ell^n_p},B_{\ell^n_q}, v, \lambda)}{n^{1/q}}.\eeas
This completes the proof.
\end{proof}
\begin{lem}\cite[Lemma 4.3]{GMM2020}\label{lem6}
	Let $1<q\leq p\leq 2$. For large enough $n$ it follows that
	\beas
		\left(\sum_{\mathbf{j}\in \mathcal{J}(m-1, n)}|\mathbf{j}|^{(1/p-1/q)q'}\right)^{1/q'}\leq C^m \frac{n^{m/q'}}{(\log n)^{m/p'}}
	\eeas
	for some constant $C>0$ and for every $m\in\Bbb{N}$.
\end{lem}
\noindent  In the following lemma, we estimate the powered coefficient sums of $X$-valued homogeneous polynomials on $B_{\ell_q^n}$ for $1<q\leq p\leq2$.
\begin{lem}\label{lem7}
Let $1<q\leq p\leq 2$, $1\leq s<\infty$ and $X$ be a finite-dimensional Banach space. Let $P\in\mathcal{P}(^m\ell^n_p, X)$ be such that 
$P(z)=\sum_{{\bf j}\in\mathcal{J}(m,n)} c_{\bf j} z_{\bf j}$, where $c_{\bf j}\in X$. 
There exist constants $C>0$ and $n_0\geq 2$, depending only on
$p,q,s$, such that for every $n\geq n_0$, every $m\in\Bbb{N}$ and every $u\in \ell^n_q$, we obtain
	\beas
	\sum_{{\bf j}\in \mathcal{J}(m, n)} \norm{c_{\bf j} u_{\bf j}}^s \leq C^{ms}  \pi_1^s(I_X) m^s e^{s\left(1+\frac{m-1}{p}\right)} \norm{u}_q^{ms}R_{p,q,s}^{ms}(n) \norm{P}_{\mathcal{P}(^m \ell_p^n, X)}^s,
	\eeas
 where $\norm{P}_{\mathcal{P}(^m\ell^n_p, X)}=\sup_{z\in B_{\ell^n_p}}\norm{P(z)}_X$ and 
	\beas R_{p,q,s}(n)=\left\{\begin{array}{lll}
\dfrac{n^{1/s-1/q}}{(\log (n))^{1/s-1/p}}
 & \text{for}\quad 1\leq s<q;\\[5mm]
1 & \text{for}\quad s\geq q.
\end{array}\right.
	 \eeas
\end{lem}
\begin{proof}
Since the identity operator $I_X$ on a finite-dimensional Banach space $X$ is $1$-summing and every $1$-summing operator is also $r$-summing for every $r\geq 1$ with 
$\pi_r(I_X)\leq \pi_1(I_X)$ (see \cite[Theorem 2.8]{DJT1995}). Thus, there is a constant $\mu>0$ such that for every choice of finitely many $x_1, \ldots, x_n\in X$, we have
\bea \label{d2}\left(\sum_{k=1}^{n}\norm{x_k}^r\right)^{\frac{1}{r}}\leq \mu\sup_{x^*\in B_{X^*}}\left(\sum_{k=1}^{n}|x^*(x_k)|^r\right)^{\frac{1}{r}}.\eea
Since $P(z)=\sum\limits_{{\bf j}\in\mathcal{J}(m,n)} c_{\bf j} z_{\bf j}$ and $u\in \ell^n_q$, thus for any ${\bf j}\in \mathcal{J}(m, n)$ and $1\leq s<\infty$, we obtain
\beas
\sum_{{\bf j}\in \mathcal{J}(m, n)} \norm{c_{\bf j} u_{\bf j}}^s 
&=& \sum_{{\bf i}\in \mathcal{J}(m-1,n)}\left(\sum_{\substack{k:\\[0.5mm] ({\bf i},k)\in \mathcal{J}(m,n)}} \norm{c_{(\bf i,k)}}^s |u_{\bf i}|^s|u_k|^s\right)\\[2mm] 
&=& \sum_{{\bf i}\in \mathcal{J}(m-1,n)}|u_{\bf i}|^s \left(\sum_{k=i_{m-1}}^{n} \norm{c_{(\bf i,k)}}^s  |u_k|^s\right).\eeas
For $m=1$, the sum over $\mathcal{J}(m-1,n)$ is interpreted using the convention $\mathcal{J}(0,n)=\{()\}$ and the condition $k\geq i_{m-1}$ becomes $k\geq i_0:=1$.
Using \eqref{d2}, H\"{o}lder's inequality and the standard monotonicity of $\ell_r$-norms on $\mathbb{C}^n$, we obtain
\beas
\sum_{{\bf j}\in \mathcal{J}(m, n)} \norm{c_{\bf j} u_{\bf j}}^s
& \leq& \sum_{{\bf i}\in \mathcal{J}(m-1,n)}|u_{\bf i}|^s \left(\left(\sum_{k=i_{m-1}}^{n}\norm{c_{(\bf i,k)}}^{sq'}\right)^{1/(sq')} \left(\sum_{k=i_{m-1}}^{n}|u_k|^{sq}\right)^{1/(sq)}\right)^s\\[2mm] 
& \leq& \sum_{{\bf i}\in \mathcal{J}(m-1,n)}|u_{\bf i}|^s \left(\left(\sum_{k=i_{m-1}}^{n}\norm{c_{(\bf i,k)}}^{sp'}\right)^{1/(sp')} \norm{u}_{sq}\right)^s\\[2mm] 
& \leq& \sum_{{\bf i}\in \mathcal{J}(m-1,n)}|u_{\bf i}|^s \left(\left(\sum_{k=i_{m-1}}^{n}\norm{c_{(\bf i,k)}}^{p'}\right)^{1/p'} \norm{u}_{q}\right)^s\\[2mm] 
& \leq& \sum_{{\bf i}\in \mathcal{J}(m-1,n)}|u_{\bf i}|^s \left(\pi_1(I_X) \sup_{x^*\in B_{X^*}}\left(\sum_{k=i_{m-1}}^{n}\norm{x^*\left(c_{(\bf i,k)}\right)}^{p'}\right)^{1/p'} \norm{u}_q\right)^s.\eeas
Applying \textrm{Lemma}~\ref{lem4} to the scalar-valued polynomial $(x^*\circ P)(z)=\sum\limits_{\mathbf{j}\in\mathcal{J}(m,n)}x^*(c_{\mathbf{j}})z_{\mathbf{j}}\in\mathcal{P}(^m\ell^n_p, \Bbb{C})$, we obtain
	\bea\label{d3}
		\left(\sum_{k=i_{m-1}}^{n}\norm{x^*\left(c_{(\bf i,k)}\right)}^{p'}\right)^{1/p'}\leq me^{1+\frac{m-1}{p}}|{\bf i}|^{1/p} \sup_{z\in B_{\ell^n_p}}\abs{x^*( P(z))}\quad \mbox{for each $\mathbf{i}\in\mathcal{J}(m-1,n)$.}
	\eea
Using \eqref{d3}, we obtain
\bea
\sum_{{\bf j}\in \mathcal{J}(m, n)} \norm{c_{\bf j} u_{\bf j}}^s
& \leq& \sum_{{\bf i}\in \mathcal{J}(m-1,n)}|u_{\bf i}|^s \left(\pi_1(I_X) me^{1+\frac{m-1}{p}}|{\bf i}|^{1/p} \sup_{x^*\in B_{X^*}}\sup_{z\in B_{\ell^n_p}}\abs{x^*( P(z))}\norm{u}_q\right)^s\nonumber\\[2mm]
&=& \sum_{{\bf i}\in \mathcal{J}(m-1,n)}|u_{\bf i}|^s \left(\pi_1(I_X) me^{1+\frac{m-1}{p}}|{\bf i}|^{1/p} \sup_{z\in B_{\ell^n_p}}\norm{P(z)}_X\norm{u}_q\right)^s\nonumber\\[2mm]
\label{e1}&=& \pi_1^s(I_X) m^s e^{s\left(1+\frac{m-1}{p}\right)} \norm{P}_{\mathcal{P}(^m \ell_p^n, X)}^s \norm{u}_q^s \sum_{{\bf i}\in \mathcal{J}(m-1,n)}|u_{\bf i}|^s |{\bf i}|^{s/p}.
\eea
Now we consider the following two cases.\\
{\bf Case 1.} Let $1\leq s<q$ and $1/h=1/s-1/q$.
Applying H\"older's inequality with exponents $q/s$ and $h/s$, and the multinomial formula, we obtain
\beas 
\sum_{{\bf i}\in \mathcal{J}(m-1,n)}|{\bf i}|^{s/p}|u_{\bf i}|^s &=&\sum_{{\bf i}\in \mathcal{J}(m-1,n)}|{\bf i}|^{s/q} |u_{\bf i}|^s |{\bf i}|^{s(1/p-1/q)}\\[2mm]
&\leq& \left(\sum_{{\bf i}\in \mathcal{J}(m-1,n)}|{\bf i}| |u_{\bf i}|^q\right)^{s/q}
    \left(\sum_{{\bf i}\in \mathcal{J}(m-1,n)}|{\bf i}|^{(1/p-1/q)h}\right)^{s/h}\\[2mm]
    &=&\left(\sum_{|\alpha|=m-1}\frac{(m-1)!}{\alpha!}\prod_{j=1}^n \abs{u_j^{q}}^{\alpha_j} \right)^{s/q}\left(\sum_{{\bf i}\in \mathcal{J}(m-1,n)}|{\bf i}|^{(1/p-1/q)h}\right)^{s/h}\\[2mm]
    &=&\norm{u}_q^{(m-1)s}\left(\sum_{{\bf i}\in \mathcal{J}(m-1,n)}|{\bf i}|^{(1/p-1/q)h}\right)^{s/h}
\eeas
Let 
\beas \frac{1}{p_0}=1-\frac{1}{s}+\frac{1}{p}\quad\text{and}\quad\frac{1}{q_0}=1-\frac{1}{s}+\frac{1}{q}.\eeas
Then, $1<q_0\leq p_0\leq2$, $1/p_0-1/q_0=1/p-1/q$, $q_0'=h$ and $1/p_0'=1/s-1/p$.
In view of \textrm{Lemma} \ref{lem6}, we obtain 
\beas 
\left(\sum_{{\bf i}\in \mathcal{J}(m-1,n)}|{\bf i}|^{(1/p-1/q)h}\right)^{1/h}=\left( \sum_{{\bf i}\in \mathcal{J}(m-1,n)}|{\bf i}|^{\left(1/p_0-1/q_0\right)q_0'}\right)^{1/q_0'}\leq C^m \frac{n^{m/q_0'}}{(\log n)^{m/p_0'}}.\eeas
From \eqref{e1}, we obtain 
\beas \sum_{{\bf j}\in \mathcal{J}(m, n)} \norm{c_{\bf j} u_{\bf j}}^s
\leq C^{ms} \pi_1^s(I_X) m^s e^{s\left(1+\frac{m-1}{p}\right)} \norm{u}_q^{ms} \left(\frac{n^{1/q_0'}}{(\log n)^{1/p_0'}}\right)^{ms}  \norm{P}_{\mathcal{P}(^m \ell_p^n, X)}^s.\eeas
{\bf Case 2.} Let $s\geq q$. Since $q\leq p$ and $|{\bf i}|\geq1$, it follows that $|{\bf i}|^{q/p}\leq |{\bf i}|$. By the
monotonicity of the sequence norms and the multinomial formula, we obtain
\beas \left(\sum_{{\bf i}\in \mathcal{J}(m-1,n)}|{\bf i}|^{s/p}|u_{\bf i}|^s \right)^{1/s}\leq \left(\sum_{{\bf i}\in \mathcal{J}(m-1,n)}|u_{\bf i}|^q |{\bf i}|^{q/p}\right)^{1/q}\leq \left(\sum_{{\bf i}\in \mathcal{J}(m-1,n)}|{\bf i}|\,|u_{\bf i}|^q\right)^{1/q}=\norm{u}_q^{m-1}.\eeas
From \eqref{e1}, we obtain 
\beas \sum_{{\bf j}\in \mathcal{J}(m, n)} \norm{c_{\bf j} u_{\bf j}}^s
\leq  \pi_1^s(I_X) m^s e^{s\left(1+\frac{m-1}{p}\right)} \norm{u}_q^{ms}\norm{P}_{\mathcal{P}(^m \ell_p^n, X)}^s.\eeas
This completes the proof.
\end{proof}
\noindent The following lemma provides the lower bounds for the mixed Bohr radius and its homogeneous counterpart.
\begin{lem} \label{lem8}
Let $1\leq p,q\leq \infty$, $1\leq s<\infty$, $\lambda>1$ and $X$ be a Banach space. Then for each $m\in\Bbb{N}$, we have  
\beas
K^s_m(B_{\ell_p^n},B_{\ell_q^n},X,\lambda)
\geq
\frac{K^s_m(B_{\ell_p^n},X,\lambda)}{n^{\frac{1}{p}-\frac{1}{\max\{p,q\}}}}.
\eeas
\end{lem}
\begin{proof}
Using the norm comparison, we have
 \beas \norm{z}_p\leq n^{\frac{1}{p}-\frac{1}{\max\{p,q\}}}\norm{z}_q.\eeas
 Let $\mu=n^{\frac{1}{p}-\frac{1}{\max\{p,q\}}}$ and $0<r<K^s(B_{\ell_p^n},X,\lambda)$. Thus, for every bounded holomorphic function $f(z)=\sum_{\alpha\in\Bbb {N}_0^n} c_\alpha z^\alpha$ on
$B_{\ell_p^n}$ with values in $X$, we have 
\beas \sup_{z\in r \Bp} \sum_{\alpha\in\mathbb{N}_0^n}\norm{c_\alpha z^\alpha}_X^s\leq\lambda\sup_{z\in \Bp}\norm{f(z)}_X^s.\eeas
Let $z\in (r/\mu) B_{\ell_q^n}$. Then, $\norm{z}_q<r/\mu$ and $\norm{z}_p\leq\mu\norm{z}_q<r$.
Thus $(r/\mu)B_{\ell_q^n}\subseteq r\, B_{\ell_p^n}$. Taking the
supremum over the smaller ball, we obtain
\beas
\sup_{z\in (r/\mu) \Bq}\sum_{\alpha\in\mathbb{N}_0^n}\norm{c_\alpha z^\alpha}_X^s\leq
\sup_{z\in r \Bp}\sum_{\alpha\in\mathbb{N}_0^n}\norm{c_\alpha z^\alpha}_X^s\leq\lambda\sup_{z\in \Bp}\norm{f(z)}_X^s.
\eeas
Since the estimate holds for every $0<r<K^s(B_{\ell_p^n},X,\lambda)$, taking the supremum over such $r$ gives the desired inequality. This completes the proof.
\end{proof}
\noindent We use the specialization of Bayart's random-sign estimate in \cite[Eq.~(8)]{GMM2020}, with coefficients $c_\alpha=m!/\alpha!$
and with $t=\min\{p,2\}$ as the exponent in \cite[Corollary 3.2]{B2012}.
\begin{lem}\cite{GMM2020, B2012} \label{lem9} 
Let $1\leq p\leq \infty$ and $m,n\geq 2$. Then there exists an $m$-homogeneous polynomial $P(z)=\sum_{\alpha\in\Lambda(m,n)} \epsilon_\alpha \frac{m!}{\alpha!} z^\alpha$
 in $n$ complex variables with $\epsilon_\alpha\in\{-1,1\}$ for every $\alpha$ such that 
 \beas \sup_{z\in\Bp}\abs{P(z)}\leq C_p (\log(m) m!)^{1-1/\min\{p,2\}} n^{1-1/\min\{p,2\}+m(1/\min\{p,2\}-1/p)} ,\eeas
 where $C_p$ depends only on $p$.
\end{lem}
\section{Main Results}
\noindent In the following result, we establish 
a dimension-dependent lower bound for the $\lambda_s$-Bohr
radius on $B_{\ell_p^n}$ for holomorphic functions with values in a
finite-dimensional complex Banach space.
\begin{thm} \label{Thm1}
	Let $1\leq p\leq \infty$, $1\leq s<\infty$, $\lambda>1$ and $X$ be a finite-dimensional Banach space. Then, for every $n\geq2$, there is a constant $B(X)>0$, depending on $X$ such that 
	\beas K^s(\Bp,X,\lambda)\geq B(X) \left(\dfrac{\lambda-1}{2\lambda-1}\right)^{1/s}\left(\dfrac{\log(n)}{n}\right)^{{\frac{1}{\min\{s,p,2\}}-\frac{1}{\min\{p,2\}}}}.\eeas

\end{thm}
\begin{proof} To prove the bound for $K^s(\Bp,X,\lambda)$, let $P\in\mathcal{P}(^m\ell^n_p, X)$ be such that $P(z)=\sum_{{\bf j}\in\mathcal{J}(m,n)} c_{\bf j} z_{\bf j}$, where $c_{\bf j}\in X$ and fix $u\in B_{\ell_p^n}$. 
We split the proof into the following two cases.\\
{\bf Case 1.} Let $1\leq p\leq 2$. By an argument similar to the one in the proof of Lemma \ref{lem7}, we obtain, for any ${\bf j}\in \mathcal{J}(m, n)$ and $1\leq s<\infty$, an analogue of \eqref{e1} as follows:
\beas
\sum_{{\bf j}\in \mathcal{J}(m, n)} \norm{c_{\bf j} u_{\bf j}}^s
\leq \pi_1^s(I_X) m^s e^{s\left(1+\frac{m-1}{p}\right)} \norm{P}_{\mathcal{P}(^m \ell_p^n, X)}^s \norm{u}_p^s \sum_{{\bf i}\in \mathcal{J}(m-1,n)}|{\bf i}|^{s/p} |u_{\bf i}|^s .\eeas
If $1\leq s<p$, apply H\"older's inequality with conjugate exponents
$p/s$ and $p/(p-s)$, and the multinomial formula, we obtain
\beas 
\sum_{{\bf i}\in \mathcal{J}(m-1,n)}|{\bf i}|^{s/p}|u_{\bf i}|^s
&\leq& \left(\sum_{{\bf i}\in \mathcal{J}(m-1,n)}|{\bf i}| |u_{\bf i}|^p\right)^{s/p}
    \left(\sum_{{\bf i}\in \mathcal{J}(m-1,n)}1\right)^{(p-s)/p}\\[2mm]
    &=&\left(\sum_{|\alpha|=m-1}\frac{(m-1)!}{\alpha!}\prod_{j=1}^n \abs{u_j^p}^{\alpha_j} \right)^{s/p}\binom{n+m-2}{m-1}^{(p-s)/p}\\[2mm]
    &=&\norm{u}_p^{(m-1)s}\binom{n+m-2}{m-1}^{(p-s)/p}.
\eeas
If $s\geq p$, then we obtain 
\beas \left(\sum_{{\bf i}\in \mathcal{J}(m-1,n)}|{\bf i}|^{s/p}|u_{\bf i}|^s \right)^{1/s}\leq \left(\sum_{{\bf i}\in \mathcal{J}(m-1,n)}|{\bf i}| |u_{\bf i}|^p \right)^{1/p}=\norm{u}_p^{m-1}.\eeas
Let $\delta =\left(p-\min\{s,p\}\right)/p$. Therefore, we obtain 
\beas
\sum_{{\bf j}\in \mathcal{J}(m, n)} \norm{c_{\bf j} u_{\bf j}}^s
&\leq& \pi_1^s(I_X) m^s e^{s\left(1+\frac{m-1}{p}\right)}\norm{u}_p^{ms}\binom{n+m-2}{m-1}^\delta  \norm{P}_{\mathcal{P}(^m \ell_p^n, X)}^s .
\eeas
Note that 
\beas e^m\geq \frac{m^{m-1}}{(m-1)!}\geq \frac{m^{m-1}}{(m-1)!}\cdot\frac{n(n+1)\cdots(n+m-2)}{(n+m)^{m-1}}&=&\frac{m^{m-1}}{(n+m)^{m-1}}\cdot\frac{(n+m-2)!}{(n-1)! (m-1)!}\\[2mm]
&=&\binom{n+m-2}{m-1}\left(\frac{m}{n+m}\right)^{m-1}.\eeas
Thus, we have 
\beas
\binom{n+m-2}{m-1}\leq e^m\left(1+\frac{n}{m}\right)^{m-1}
\eeas
and consequently,
\beas
\sup_{u\in \Bp}\sum_{{\bf j}\in \mathcal{J}(m, n)} \norm{c_{\bf j} u_{\bf j}}^s\leq \pi_1^s(I_X) m^s e^{s\left(1+\frac{m-1}{p}\right)}e^{m\delta}\left(1+\frac{n}{m}\right)^{(m-1)\delta} \norm{P}_{\mathcal{P}(^m \ell_p^n, X)}^s .\eeas
In view of \eqref{Defi3}, we obtain
\bea\label{e2}
K^s_m\left(\Bp,X,\lambda\right)\geq \left(\frac{\lambda}{\pi_1^s(I_X)m^s e^{s\left(m+1-\frac{1}{p}\right)}e^{m\delta}}\right)^{\frac{1}{ms}}\left(1+\frac{n}{m}\right)^{-\frac{(m-1)}{m}\cdot\frac{\delta}{s}}\eea
for every $m$, $1\leq s<\infty$ and $\lambda>1$. Note that
\beas \left(1+\frac{n}{m}\right)^{-\left(1-\frac{1}{m}\right)}\geq 2^{-\left(1-\frac{1}{m}\right)}\min\left\{1, \left(\frac{n}{m}\right)^{-\left(1-\frac{1}{m}\right)}\right\}\geq\frac{1}{2}\min\left\{1, \left(\frac{m n^{\frac{1}{m}}}{n}\right)\cdot \frac{1}{m^{1/m}}\right\}.\eeas
Let us consider the function $g: (0, \infty)\to \Bbb{R}$ defined by $g(x)= x n^{1/x}$, where $n\geq 2$. Thus, we obtain $g'(x)=n^{1/x}\left(1-\log (n)/x\right)$, which
shows that the function $g$ is strictly decreasing on $(0,\log(n))$ and strictly increasing on $(\log (n), \infty)$. Therefore, the function $g$ attains its unique global minimum at $x=\log(n)$ and consequently, for every $m\in\Bbb{N}$, we have $m n^{1/m}\geq \min_{x>0} g(x)=e\log(n)$.
Similarly, the function $h: (0, \infty)\to \Bbb{R}$ defined by $h(x)= x^{-1/x}$ 
attains its unique global minimum at $x=e$ and consequently, for every $m\in\Bbb{N}$, we have $m^{-1/m}\geq \min_{x>0} h(x)=e^{-1/e}$. Thus, we have
\beas \left(1+\frac{n}{m}\right)^{-\left(1-\frac{1}{m}\right)}\geq
\frac{1}{2}\min\left\{1, \left(\frac{e\log(n)}{n}\right)\cdot \frac{1}{e^{\frac{1}{e}}}\right\}=
\frac{1}{2}\min\left\{1, \left(\frac{e\log(n)}{ n}\right)\cdot \frac{1}{e^{\frac{1}{e}}}\right\}.\eeas
Using the fact that $e^{1/e}>1$ and $e\log(n)/n<1$ for all $n\in\Bbb{N}$, we have 
\bea\label{e3}\left(1+\frac{n}{m}\right)^{-\left(1-\frac{1}{m}\right)}\geq \frac{1}{2}\left(\frac{e\log(n)}{ n}\right)\cdot \frac{1}{e^{\frac{1}{e}}}=C_1\left(\frac{\log(n)}{ n}\right),\eea
which holds for all $m,n$, where $C_1=e^{1-1/e}/2$. Since $1/p'\in [0, 1]$, it follows that $C_1^{1/p'}\geq \min\{1, C_1\}$.
For $n=1$ and $m\in\Bbb{N}$, we have 
\bea\label{e4}\left(1+\frac{n}{m}\right)^{-\left(1-\frac{1}{m}\right)}\geq\frac{1}{2}\min\left\{1, \frac{1}{m^{1/m}}\right\}\geq \frac{1}{2}\min\left\{1, \frac{1}{e^{1/e}}\right\}=\frac{1}{2e^{1/e}}.\eea
Since $\pi_1(I_X)\geq 1$, $m\geq 1$ and $0\leq \frac{1-1/p}{m}\leq 1$, we have
\beas\pi_1^{-1/m}(I_X)\,m^{-1/m}\,e^{-(m+1-1/p)/m}\geq \pi_1^{-1}(I_X)\,e^{-1/e}\,e^{-2}=:C_2(X)>0.\eeas
 From \eqref{e2}, \eqref{e3} and \eqref{e4}, we conclude that for every $m,n\in\mathbb {N}$, $1\leq s<\infty$, $\lambda>1$ and $1\leq p\leq2$, we obtain
\bea\label{e7}\inf\limits_{m\in \Bbb{N}} \left\{K^s_m\left(\Bp,X,\lambda\right)\right\}\geq B_1(X)\left(\frac{\log(n)}{n}\right)^{\dfrac{1}{\min\{s,p\}}-\dfrac{1}{p}},\eea
where $B_1(X):=C_2(X)\min\{1, C\}>0$, depends only on $X$. \\[2mm]
\smallskip
\noindent{\bf Case 2. }
Let $2<p\leq\infty$.
Note that the composition $Q:=P\circ D_u \in \mathcal{P}(^m \ell^n_\infty,X)$, where $D_u: \ell^n_\infty\to \ell^n_p$ is a diagonal operator, defined by $D_u(w)=(u_1w_1,\ldots, u_nw_n)$. Therefore, 
\beas Q(w)=(P\circ D_u)(w)=P(u_1w_1,\ldots, u_nw_n)=\sum_{\alpha \in\Lambda(m,n)}c_{\alpha} u^{\alpha}w^\alpha\eeas
is an $m$-homogeneous polynomial on $\ell^n_\infty$ with coefficients $b_\alpha := c_\alpha u^\alpha\in X$.
 Since $u\in\Bp$ and $w\in \overline{\Bi}$, it follows that $u\cdot w\in \Bp$ and $\norm{Q(w)}_X=\norm{P(u\cdot w)}_X\leq \sup_{v\in\Bp}\norm{P(v)}_X$. Consequently,
 $\norm{Q}_{\mathcal{P}(^m \ell_\infty^n, X)}\leq \norm{P}_{\mathcal{P}(^m \ell_p^n, X)}$.
For this case, we use the hypercontractive Bohnenblust-Hille inequality \cite[Theorem 1]{DFOOS2011}, which states that there is a constant $C>0$ such that for each $m$-homogeneous polynomial $P:\Bbb{C}^n\to\Bbb{C}$ with $P(z)=\sum_{\Lambda(m,n)} c_\alpha z^\alpha$, we have 
\bea\label{e5}\left(\sum_{\Lambda(m,n)} \abs{c_\alpha}^{\frac{2m}{m+1}}\right)^{\frac{m+1}{2m}}\leq C^m\sup_{z\in\Bi}\abs{\sum_{\Lambda(m,n)} c_\alpha z^\alpha}.\eea
 In view of \eqref{d2} and \eqref{e5}, we have 
\bea \left(\sum_{\alpha \in\Lambda(m,n)}\norm{b_{\alpha}}^{\frac{2m}{m+1}}\right)^{\frac{m+1}{2m}}&\leq& \pi_1(I_X)\sup_{x^*\in B_{X^*}}\left(\sum_{\alpha \in\Lambda(m,n)}|x^*(b_\alpha)|^{\frac{2m}{m+1}}\right)^{\frac{m+1}{2m}}\nonumber\\[2mm]
&\leq&  C^m\pi_1(I_X)\sup_{z\in\Bi} \sup_{x^*\in B_{X^*}}\abs{x^*(Q(z))}\nonumber\\[2mm]
&=&  C^m\pi_1(I_X)\norm{Q}_{\mathcal{P}(^m \ell_\infty^n, X)}\nonumber\\[2mm]
\label{e6}&\leq& C^m\pi_1(I_X)\norm{P}_{\mathcal{P}(^m \ell_p^n, X)}.\eea
Applying H\"{o}lder's inequality and \eqref{e6}, we obtain 
\bea \sum_{\alpha \in\Lambda(m,n)}\norm{b_{\alpha}}&\leq &\left(\sum_{\alpha \in\Lambda(m,n)}\norm{b_{\alpha}}^{\frac{2m}{m+1}}\right)^{\frac{m+1}{2m}} \left(\sum_{\alpha \in\Lambda(m,n)}1\right)^{\frac{m-1}{2m}}\nonumber\\[2mm]
&\leq&  C^{m}\pi_1(I_X)\norm{P}_{\mathcal{P}(^m \Bbb{C}^n, X)}\binom{n+m-1}{m}^{\frac{m-1}{2m}}\nonumber\\[2mm]
\label{g1}&\leq&  C^{m}\pi_1(I_X)\left(e\left(1+\frac{n}{m}\right)\right)^{\frac{m-1}{2}}\norm{P}_{\mathcal{P}(^m \Bbb{C}^n, X)}.\eea
For each $x^*\in B_{X^*}$,  the polynomial
\beas
g(w):=(x^*\circ Q)(w)=x^*\left(\sum_{|\alpha|=m}b_\alpha w^\alpha\right)=\sum_{|\alpha|=m}x^*(b_\alpha)\,w^\alpha
\eeas
is scalar-valued, with coefficients  $x^*(b_\alpha)$. On $\mathbb{T}^n$, with normalized
Haar measure $d\sigma$, the monomials $\zeta^\alpha$ are orthonormal. Applying Parseval's identity to $g$ on $\mathbb{T}^n$, we obtain
\beas
\sum_{|\alpha|=m}|x^*(b_\alpha)|^2=\int_{\mathbb T^n}|x^*(Q(w))|^2\,d\sigma(w).
\eeas
For every $w\in\mathbb{T}^n$, we have $|w_j|=1$ and $|u_jw_j|=|u_j|$. Thus,
$(u_1w_1,\ldots,u_nw_n)\in B_{\ell_p^n}$ for $u\in \Bp$ and $w\in\mathbb{T}^n$.
Thus, we have 
\beas
\norm{Q(w)}_X=\norm{P(u_1w_1,\ldots,u_nw_n)}_X\leq \norm{P}_{\mathcal{P}(^m \ell_p^n,X)}.\eeas
Hence, for every $x^*\in B_{X^*}$, we obtain 
$\abs{x^*(Q(w))}\leq\norm{x^*}_{X^*}\norm{Q(w)}_X\leq\norm{P}_{\mathcal{P}(^m \ell_p^n,X)}$.
Consequently,
\beas
\sum_{|\alpha|=m}|x^*(b_\alpha)|^2=\int_{\mathbb T^n}|x^*(Q(w))|^2\,d\sigma(w)\leq\norm{P}_{\mathcal{P}(^m \ell_p^n,X)}^2.\eeas
In view of \eqref{d2}, we have 
\bea\label{g2}
\left(\sum_{|\alpha|=m}\norm{b_\alpha}_X^2\right)^{1/2}\leq \pi_1(I_X)\sup_{x^*\in B_{X^*}}\left(\sum_{|\alpha|=m}|x^*(b_\alpha)|^2\right)^{1/2}
\leq \pi_1(I_X)\norm{P}_{B_{\ell_p^n}}.
\eea
Let $1<s<2$. Applying H\"older's inequality with conjugate exponents $1/(2-s)$ and $1/(s-1)$, and from \eqref{g1} and \eqref{g2}, we obtain
\bea \sum_{|\alpha|=m}\norm{b_\alpha}_X^s&=&\sum_{|\alpha|=m}\norm{b_\alpha}_X^{2-s}\cdot\norm{b_\alpha}_X^{2(s-1)}\nonumber\\[2mm]
&\leq&\left(\sum_{|\alpha|=m}\norm{b_\alpha}_X\right)^{2-s}\left(\sum_{|\alpha|=m}\norm{b_\alpha}_X^2\right)^{s-1}\nonumber\\[2mm]
&\leq&\left(C^{m}\pi_1(I_X)\norm{P}_{\mathcal{P}(^m \Bbb{C}^n, X)}e^\frac{m-1}{2}\left(1+\frac{n}{m}\right)^{\frac{m-1}{2}}\right)^{2-s}\left(\pi_1(I_X)\norm{P}_{B_{\ell_p^n}}\right)^{2(s-1)}\nonumber\\[2mm]
\label{g3}&\leq& C^{m(2-s)}\pi_1^s(I_X)e^\frac{(m-1)(2-s)}{2}\left(1+\frac{n}{m}\right)^{\frac{(m-1)(2-s)}{2}}\norm{P}^s_{B_{\ell_p^n}}.
\eea
For $s=1$, we obtain \eqref{g1} and for $s\geq2$, we obtain 
\bea\label{g4}
\left(\sum_{|\alpha|=m}\norm{b_\alpha}_X^s\right)^{1/s}\leq \left(\sum_{|\alpha|=m}\norm{b_\alpha}_X^2\right)^{1/2}\leq \pi_1(I_X)\norm{P}_{B_{\ell_p^n}}.
\eea
From \eqref{g1}, \eqref{g3} and \eqref{g4}, we conclude that there is a constant $A>0$ such that
\beas \sup_{u\in\Bp} \sum_{|\alpha|=m}\norm{c_\alpha u^\alpha}_X^s\leq A^{ms}\pi_1^s(I_X)\left(e\left(1+\frac{n}{m}\right)\right)^{\dfrac{(m-1)(2-\min\{s,2\})}{2}}\norm{P}^s_{B_{\ell_p^n}}.\eeas
In view of \eqref{Defi3}, we obtain
\beas
K^s_m\left(\Bp,X,\lambda\right)\geq A^{-1}\left(\frac{\lambda}{\pi_1^s(I_X)e^{\frac{(m-1)(2-\min\{s,2\})}{2}}}\right)^{\frac{1}{ms}}\left(1+\frac{n}{m}\right)^{-\dfrac{(m-1)}{2m}\cdot\dfrac{(2-\min\{s,2\})}{s}}\eeas
for every $m$, $1\leq s<\infty$, $\lambda>1$ and $2<p\leq \infty$. Note that
\beas \left(1+\frac{n}{m}\right)^{-\left(\frac{1}{2}-\frac{1}{2m}\right)}\geq 2^{-\left(\frac{1}{2}-\frac{1}{2m}\right)}\min\left\{1, \left(\frac{n}{m}\right)^{-\left(\frac{1}{2}-\frac{1}{2m}\right)}\right\}\geq\frac{1}{\sqrt{2}}\min\left\{1, \left(\frac{m n^{\frac{1}{m}}}{n}\right)^{1/2}\cdot \frac{1}{m^{1/2m}}\right\}.\eeas
Using a similar argument as above, 
we conclude that there is a constant $B_2(X)>0$, only depending on $X$, such that for every $n\in\Bbb{N}$, $1\leq s<\infty$, $\lambda>1$ and $2<p\leq \infty$, we obtain
\bea\label{e8}\inf\limits_{m\in \Bbb{N}} \left\{K^s_m\left(\Bp,X,\lambda\right)\right\}\geq B_2(X)\left(\frac{\log (n)}{n}\right)^{\dfrac{1}{\min\{s,2\}}-\dfrac{1}{2}}.\eea
In view of \textrm{Lemma} \ref{lem1}, \eqref{e7} and \eqref{e8}, we obtain the desired conclusion. This completes the proof.
\end{proof}
\noindent In the following result, we establish the sharp asymptotic order for $\lambda_{s}$-arithmetic Bohr radius of identity operator on Banach spaces.
\begin{thm}\label{thm:sharp-arithmetic}
Let $1\leq p\leq\infty$, $1\leq s<\infty$ and $\lambda>1$,
and let $X$ be a nonzero finite-dimensional complex Banach space.
Then, for every $n\geq2$, there exist constants $B(X)>0$ and $C=C(p,s,\lambda)>0$,
independent of $n$, such that 
\bs\beas
B(X)\left(\frac{\lambda-1}{2\lambda-1}\right)^{1/s}
n^{-1/p}\left(\frac{\log n}{n}\right)^{\frac{1}{\min\{s,p,2\}}-\frac{1}{\min\{p,2\}}}\leq A^s(B_{\ell_p^n},X,\lambda)\leq C n^{-1/p}\left(\frac{\log n}{n}\right)^{\frac{1}{\min\{s,p,2\}}-\frac{1}{\min\{p,2\}}}.
\eeas\es
Thus, for every $n\geq2$, we have
\beas
A^s(B_{\ell_p^n},X,\lambda)\sim n^{-1/p}\left(\frac{\log n}{n}\right)^{\frac{1}{\min\{s,p,2\}}-\frac{1}{\min\{p,2\}}}.
\eeas
\end{thm}
\begin{proof}
We first establish the lower bound. 
In view of Lemmas~\ref{lem5}  and \ref{lem8}, and Theorem~\ref{Thm1}, we obtain
\beas
A^s(B_{\ell_p^n},X,\lambda)\geq K^s(B_{\ell_p^n},B_{\ell_\infty^n},X,\lambda)&\geq& n^{-1/p}K^s(B_{\ell_p^n},X,\lambda)\\
&\geq& B(X)\left(\frac{\lambda-1}{2\lambda-1}\right)^{1/s}
n^{-1/p}
\left(\frac{\log n}{n}\right)^{
   \frac{1}{\min\{s,p,2\}}-\frac{1}{\min\{p,2\}}}.
\eeas
Now we establish the upper bound.
Let $r=(r_1,\ldots,r_n)\in\mathbb{R}_{\geq0}^n$ satisfy
\bea\label{k3}\sum_{\alpha\in\mathbb N_0^n}\norm{c_\alpha}^s\, r^{s\alpha}\leq\lambda\sup_{z\in \Bp}\norm{f(z)}_X^s\eea
for every bounded holomorphic function $f(z)=\sum_{\alpha}c_\alpha z^\alpha$ on $B_{\ell_p^n}$ with values in $X$.
Let $g(z)=\sum_{\alpha\in \mathbb{N}^{n}_{0}} a_\alpha z^\alpha$ be a scalar-valued  bounded holomorphic function on $B_{\ell_p^n}$.
Fix $x\in X$ with $\norm{x}_X=1$ and we define $f(z)=g(z)x=\sum_{\alpha\in \mathbb{N}^{n}_{0}} \left(a_\alpha x\right) z^\alpha$. Then, $f$ is an $X$-valued holomorphic function with coefficients 
$a_\alpha x$ and $\sup_{z\in\Bp}\norm{f(z)}_X=\sup_{z\in\Bp}|g(z)|$.
Using \eqref{k3}, we have 
\beas
\sum_{\alpha\in \mathbb{N}^{n}_{0}} |a_\alpha|^s r^{s\alpha}=\sum_{\alpha\in \mathbb{N}^{n}_{0}} \norm{a_\alpha x}_X^s r^{s\alpha}
\leq \lambda \sup_{z\in B_{\ell^n_p}}\norm{f(z)}_X^s= \lambda\sup_{z\in\Bp}|g(z)|^s.\eeas
Since $g$ was arbitrary, this gives $A^s(B_{\ell_p^n},X,\lambda)\leq A^s(B_{\ell_p^n},\mathbb C,\lambda)$.\\
Suppose that $s=1$. In view of the upper bound estimate of $A^s(B_{\ell_p^n},\mathbb C,\lambda)$ \cite[Theorem 4.1]{DMP2008}, there is a constant $C>0$ such that
\beas
A^1(B_{\ell_p^n},X,\lambda)\leq C n^{-1/p}\left(\frac{\log n}{n}\right)^{1-1/\min\{p,2\}}.\eeas
Suppose that $s>1$. Fix an arbitrary vector $r=(r_1,\ldots,r_n)\in \Bbb{R}^n_{\geq0}$ satisfying the
defining inequality for $A^s(B_{\ell_p^n},X,\lambda)$. We first show that $\norm{r}_p\leq1$.  We consider a linear polynomial $L(z)=\sum_{j=1}^n b_jz_j$, where $b_j\geq 0$. 
For $1\leq p<\infty$, we set $b_j=r_j^{p-1}/\norm{r}_p^{p-1}$ for $j=1,\ldots,n$. For $p=\infty$, we choose an index $j_0$ such that $r_{j_0}=\norm{r}_p$ and we consider 
$L(z)=z_{j_0}$. Thus, we have
\beas \sup_{z\in \Bp}\norm{L(z)}\leq 1\quad\text{and}\quad L(r)=\norm{r}_p.\eeas
In view of the multinomial formula, we have 
\beas
(L(z))^k=\sum_{|\alpha|=k}c_\alpha z^\alpha\quad \mbox{for each $k\geq1$, where}\quad c_\alpha=\frac{k!}{\alpha!}b^\alpha\geq0.\eeas
Fix $x\in X$ with $\norm{x}_X=1$ and we define an $X$-valued $k$-homogeneous polynomial $F_k(z)=(L(z))^k x=\sum_{|\alpha|=k}d_\alpha z^\alpha$, where $d_\alpha=c_\alpha x$.
Thus, we have $\sup_{z\in \Bp}\norm{F_k(z)}\leq1$, $\norm{d_\alpha}_X=c_\alpha$ and 
\bea\label{k1} \sum_{|\alpha|=k} c_\alpha^s  r^{s\alpha}=\sum_{\alpha\in \mathbb{N}^{n}_{0}} \norm{d_\alpha }_X^s r^{s\alpha}
\leq \lambda \sup_{z\in B_{\ell^n_p}}\norm{F_k(z)}_X^s\leq\lambda.\eea
Using \eqref{k1} and H\"older's inequality, we obtain
\beas
\norm{r}_p^k=\sum_{|\alpha|=k}c_\alpha  r^\alpha&\leq& \left(\sum_{|\alpha|=k}c_\alpha^s  r^{s\alpha}\right)^{1/s}\left(\sum_{|\alpha|=k} 1\right)^{1-1/s}\leq \binom{n+k-1}{k}^{1-1/s}\lambda^{1/s}.
\eeas
Taking the $k$-th root gives
\beas \norm{r}_p\leq\binom{n+k-1}{k}^{(1-1/s)/k}\lambda^{1/(ks)}.\eeas
Here $n$ is fixed, while $k$ ranges over all
positive integers. Since
\beas 1\leq \binom{n+k-1}{k}=\binom{n+k-1}{n-1}\leq (n+k-1)^{n-1},\eeas
we have
\beas 0\leq \frac{1}{k}\log\binom{n+k-1}{k}\leq \frac{n-1}{k}\log(n+k-1).\eeas
For fixed $n$, we have $\log(n+k-1)\leq\log(2k)$ for all $k\geq n-1$ and $\lim_{k\to\infty}\log(2k)/k=0$. Hence, $\binom{n+k-1}{k}^{1/k}\to1$ as $k\to\infty$. Since 
$\lambda^{1/(ks)}\to1$ as well, we conclude that $r_j\leq \norm{r}_p\leq1$ for every $j$. \\
If $s\geq\min\{p,2\}:=t$, we have
\beas\frac{\sum_{j=1}^n r_j}{n}=\frac{\norm{r}_1}{n}\leq n^{-1/p}\norm{ r}_p\leq n^{-1/p}\eeas
and hence, $A^s(B_{\ell_p^n},X,\lambda)\leq n^{-1/p}$.\\
Let $1<s<\min\{p,2\}$. We claim that
\beas \frac{\sum_{j=1}^n r_j}{n}\leq C n^{-1/p} \left(\frac{\log n}{n}\right)^{\frac{1}{s}-\frac{1}{t}},\eeas
where $C$ is independent of $n$ and $r$.
Let $m=\lfloor\log n\rfloor$ (the greatest integer less than or equal to $\log(n)$) for sufficiently large $n$ so that $2\leq m\leq\log(n)\leq n$.\\
 If $\sum_{j=1}^n r_j<2m$, then
\beas \frac{\sum_{j=1}^n r_j}{n}<\frac{2m}{n}\leq\frac{2\log n}{n}.\eeas
Using the fact that $n^\gamma=e^{\gamma\log(n)}\geq \gamma\log(n)$, $p\geq t$ and $1-1/p-1/s+1/t\geq1-1/s>0$, we deduce that
\beas
\frac{(\log(n))/n}{n^{-1/p}(\log(n)/n)^{1/s-1/t}}=\frac{(\log(n))^{1-1/s+1/t}}{n^{1-1/p-1/s+1/t}}\leq \frac{(\log(n))^{1-1/s+1/t}}{(1-1/p-1/s+1/t)\log(n)}
\longrightarrow 0\mbox{ as }n\to\infty.
\eeas
Hence,
\beas
\frac{\sum_{j=1}^n r_j}{n}<\frac{2\log n}{n}\leq C n^{-1/p}\left(\frac{\log n}{n}\right)^{1/s-1/t}.\eeas
Suppose that $\sum_{j=1}^n r_j\geq2m$. For $1\leq k\leq m$, let
\beas T_k=\sum_{\substack{1\leq i_1,\ldots,i_k\leq n\\
                 i_1,\ldots,i_k\ \mathrm{distinct}}}r_{i_1}\cdots r_{i_k}\quad\text{and}\quad T_0=1.\eeas
Since $r_j\leq1$ for every $j$, after choosing any $k<m$ distinct indices, the sum of the remaining coordinates is 
\beas \sum_{j\notin\{i_1,\ldots,i_k\}}r_j =\sum_{j=1}^n r_j-\sum_{l=1}^k r_{i_l} \geq \sum_{j=1}^n r_j-k\geq \sum_{j=1}^n r_j-m\geq\frac{\sum_{j=1}^n r_j}{2}.\eeas
Grouping the terms of $T_{k+1}$ according to their first $k$ indices,
we obtain, for $1\leq k<m$,
\beas
T_{k+1}=
\sum_{\substack{1\leq i_1,\ldots,i_k\leq n\\ i_1,\ldots,i_k\ \mathrm{distinct}}}r_{i_1}\cdots r_{i_k}\cdot\left(\sum_{j\notin\{i_1,\ldots,i_k\}}r_j\right)
\geq \frac{\sum_{j=1}^n r_j}{2}T_k.
\eeas
The same inequality holds for $k=0$, since $T_0=1$ and $T_1=\sum_{j=1}^n r_j$.
Iterating this inequality gives $T_m\geq( (\sum_{j=1}^n r_j)/2)^m$. Since subset
$I\subseteq\{1,\ldots,n\}$ with $|I|=m$ occurs in exactly $m!$ orders in the sum defining $T_m$, it follows that
\bea\label{k2}
\sum_{\substack{I\subseteq\{1,\ldots,n\}\\ |I|=m}}\prod_{j\in I}r_j=\frac{T_m}{m!}\geq\frac{((\sum_{j=1}^n r_j)/2)^m}{m!}.\eea
Using H\"older's inequality, we obtain
\beas
\sum_{\substack{I\subseteq\{1,\ldots,n\}\\ |I|=m}}\prod_{j\in I}r_j\leq \left(\sum_{\substack{I\subseteq\{1,\ldots,n\}\\ |I|=m}}\prod_{j\in I}r_j^s\right)^{1/s}\left(\sum_{\substack{I\subseteq\{1,\ldots,n\}\\ |I|=m}} 1\right)^{1-1/s}
\leq
\binom{n}{m}^{1-1/s}
\left(\sum_{\substack{I\subseteq\{1,\ldots,n\}\\ |I|=m}}\prod_{j\in I}r_j^s\right)^{1/s}.
\eeas
Using $\binom{n}{m}\leq n^m/m!$ and from \eqref{k2}, we have 
\bea\label{k4}
m!\left(\sum_{\substack{I\subseteq\{1,\ldots,n\}\\ |I|=m}}\prod_{j\in I}r_j^s\right)^{1/s}\geq m!\left(\frac{n^m}{m!}\right)^{1/s-1}\frac{(\sum_{j=1}^n r_j)^m}{2^m m!}= \frac{(m!)^{1-1/s}}{2^m}\left(\frac{\sum_{j=1}^n r_j}{n}\right)^m n^{m/s}.\eea
In view of \textrm{Lemma} \ref{lem9}, there exist signs $\epsilon_\alpha\in\{-1,1\}$ such that
the polynomial $P_m(z)=\sum_{|\alpha|=m}\epsilon_\alpha(m!/\alpha!)z^\alpha$ satisfies
\bea\label{k5}
\sup_{z\in\Bp}\abs{P_m(z)}\leq C_p\bigl((\log m)m!\bigr)^{1-1/t} n^{m(1/t-1/p)+1-1/t}.
\eea
Fix $x\in X$ with $\norm{x}_X=1$ and we define an $X$-valued $m$-homogeneous polynomial $Q_m(z)=P_m(z)x=\sum_{|\alpha|=m}\left(\epsilon_\alpha\frac{m!}{\alpha!}x\right)z^\alpha$. Applying \eqref{k3} to the $X$-valued polynomial $Q_m(z)$, we obtain
\beas\sum_{|\alpha|=m}\left(\frac{m!}{\alpha!}\right)^s r^{s\alpha}=\sum_{|\alpha|=m}\norm{\epsilon_\alpha\frac{m!}{\alpha!}x}_X^s\, r^{s\alpha}\leq \lambda \sup_{z\in\Bp}\norm{Q_m(z)}_X^s=\lambda\sup_{z\in\Bp}\abs{P_m(z)}^s.\eeas
If $\alpha$ is square-free, then each of its entries is either $0$ or $1$. In this case, $\alpha!=1$ and $r^\alpha=\prod_{j\in I}r_j$, where
$I=\{j:\alpha_j=1\}$. Thus, we have 
\beas m!\left(\sum_{\substack{I\subseteq\{1,\ldots,n\}\\ |I|=m}}\prod_{j\in I}r_j^s\right)^{1/s}
\leq\lambda^{1/s}\sup_{z\in\Bp}\abs{P_m(z)}.
\eeas
From \eqref{k4} and \eqref{k5}, we have
\beas &&2^{-m}(m!)^{1-1/s}\left(\frac{\sum_{j=1}^n r_j}{n}\right)^m  n^{m/s}\leq\lambda^{1/s}C_p\bigl((\log m)m!\bigr)^{1-1/t}n^{m(1/t-1/p)+1-1/t},\\[2mm]\text{\it i.e.,}
&&\frac{\sum_{j=1}^n r_j}{n}\leq 2\lambda^{1/(ms)}C_p^{1/m}(\log m)^{(1-1/t)/m}n^{(1-1/t)/m}(m!)^{(1/s-1/t)/m}n^{1/t-1/p-1/s}.\eeas
Since $m=\lfloor\log n\rfloor\geq \log(n)-1\geq(\log n)/2$ for sufficiently
large $n$ and $t\leq 2$, we have
\beas
n^{(1-1/t)/m}=\exp\left(\left(1-\frac{1}{t}\right)\frac{\log(n)}{m}\right)\leq \exp\left(2\left(1-\frac{1}{t}\right)\right)\leq e.
\eeas
The other factors preceding the factorial are also bounded
independently of $n$. Using $(m!)^{1/m}\leq m\leq\log n$, we obtain
\beas
\frac{\sum_{j=1}^n r_j}{n}\leq C n^{-1/p}
\left(\frac{\log n}{n}\right)^{1/s-1/t}.
\eeas
Increasing $C$ covers the remaining $n\geq2$.
By the above argument, there is a constant $C_1>0$ and an integer $N\geq3$ such that
\beas
\frac{\sum_{j=1}^n r_j}{n}\leq C_1 n^{-1/p}
\left(\frac{\log n}{n}\right)^{1/s-1/t}\quad \text{holds\, for}\quad n\geq N.
\eeas
For $2\leq n<N$, we use the bound $(\sum_{j=1}^n r_j)/n\leq n^{-1/p}$ to obtain
\beas 
\frac{\sum_{j=1}^n r_j}{n}\leq
\left(\frac{n}{\log n}\right)^{1/s-1/t}
n^{-1/p}\left(\frac{\log n}{n}\right)^{1/s-1/t}.
\eeas
Since the range $2\leq n<N$ is finite, we choose
\beas
C=\max\left\{C_1,\,\max_{2\leq n<N}\left(\frac{n}{\log n}\right)^{1/s-1/t}\right\}.\eeas
With this choice, the estimate
\beas
\frac{\sum_{j=1}^n r_j}{n}\leq C n^{-1/p}
\left(\frac{\log n}{n}\right)^{1/s-1/t}
\eeas
holds for every $n\geq2$, where $C$ is independent of $n$ and $r$. Hence, we obtain
\beas A^s(B_{\ell_p^n},X,\lambda)\leq C n^{-1/p}\left(\frac{\log n}{n}\right)^{1/s-1/t}.\eeas
 This completes the proof.
\end{proof}
\begin{rem}
In \textrm{Theorem} \ref{thm:sharp-arithmetic}, for $s=1$, we obtain the exact asymptotic estimate of $A^1(B_{\ell_p^n},X,\lambda)$ as in \cite[Theorem 3.3]{KM2025} (see also \cite[Remark 2]{DF2011}).
\end{rem}
\noindent In the following result, we establish the sharp asymptotic order for $\lambda_{s}$-Bohr radius of identity operator on Banach spaces.
\begin{thm} \label{Thm12}
	Let $1\leq p\leq \infty$, $1\leq s<\infty$, $\lambda>1$ and $X$ be a finite-dimensional Banach space. Then, for every $n\geq2$, we have 
\beas
K^s(B_{\ell_p^n},X,\lambda)\sim \left(\frac{\log n}{n}\right)^{\frac{1}{\min\{s,p,2\}}-\frac{1}{\min\{p,2\}}}.
\eeas
\end{thm}
\begin{proof} The lower bound is given by Theorem~\ref{Thm1}. For the upper bound,
in view of \textrm{Theorem} \ref{thm:sharp-arithmetic} and \textrm{Lemma} \ref{lem5}, there is a constant $C>0$, independent of $n$, such that
\beas K^s(\Bp,X,\lambda)\leq C\left(\dfrac{\log(n)}{n}\right)^{{\frac{1}{\min\{s,p,2\}}-\frac{1}{\min\{p,2\}}}}.\eeas
Together with the lower bound, this proves the stated asymptotic order. This completes the proof.
\end{proof}
\noindent In the following result, we establish the sharp asymptotic order of $\lambda_{s}$-mixed Bohr radius of identity operator on Banach spaces.
In this result, we identify the parameter ranges in which the radius stays bounded below by a positive constant independent of $n$ and determine its sharp rate of decay in the remaining ranges.
\begin{thm}\label{Thm2}
Let $1\leq p,q\leq\infty$ with $q\neq1$, $1\leq s<\infty$
and $\lambda>1$. Let $X$ be a nonzero finite-dimensional complex
Banach space. Then, for $n\geq2$, we have
\beas 
	K^s(\Bp, \Bq, X, \lambda)\sim \left\{\begin{array}{ll}
\dfrac{(\log n)^{\frac{1}{\min\{s,p\}}-\frac{1}{p}}}{n^{\frac{1}{\min\{s,p\}}-\frac{1}{q}}}, & \text{if } 1\leq p\leq2 \text{ and } \min\{s,p\}<q,\\[5mm]
1,& \text{if } 1\leq p\leq2 \text{ and } q\leq\min\{s,p\},\\[5mm]
\dfrac{(\log n)^{\frac{1}{\min\{s,2\}}-\frac{1}{2}}}{n^{\frac{1}{p}+\frac{1}{\min\{s,2\}}-\frac{1}{2}-\frac{1}{q}}}, & \text{if } 2<p\leq\infty \text{ and } \frac{1}{p}+\frac{1}{\min\{s,2\}}-\frac{1}{2}>\frac{1}{q}, \\[5mm]
1,
& \text{if } 2<p\leq\infty \text{ and } \frac{1}{p}+\frac{1}{\min\{s,2\}}-\frac{1}{2}\leq\frac{1}{q}.
\end{array}\right.
\eeas
For $q=1$, $K^s(\Bp, \Bq, X, \lambda)\sim 1$ for every $1\leq p\leq \infty$ and $\lambda>1$.
Here, $1/\infty=0$ and the comparison constants are independent of $n$.
\end{thm}
\begin{proof} For $q=1$, $1\leq p\leq \infty$ and $1\leq s<\infty$, we observe that 
\beas \frac{1}{p}-1+\frac{1}{\min\{s,p,2\}}-\frac{1}{\min\{p,2\}}=\left(\frac{1}{\min\{s,p,2\}}-1\right)+\left(\frac{1}{p}-\frac{1}{\min\{p,2\}}\right)\leq0. \eeas
The upper bound of $K^s(\Bp, \Bq, X, \lambda)$ for $q\neq1$ follows from \textrm{Theorem} \ref{thm:sharp-arithmetic} and \textrm{Lemma} \ref{lem5}.
To prove the bound for $K^s(\Bp,\Bq,X,\lambda)$, we consider the following cases. \\[2mm]
{\bf Case 1.} Let $p\leq q$ and $q>1$. Let $P(z)=\sum_{\alpha \in\Lambda(m,n)}c_{\alpha}z^{\alpha}\in \mathcal{P}(^m \ell^n_p,X)$ be an $m$-homogeneous polynomial. Let $w\in \Bq$. Using the norm comparison, we have $\norm{w}_p< n^{\frac{1}{p}-\frac{1}{q}}$. 
We can write $w$ as $w=\mu u$ with $\mu=n^{ \frac{1}{p}-\frac{1}{q}}$ and $u=w/\mu\in \Bp$. Thus, we obtain 
\beas
\sup_{w\in \Bq}\sum_{\alpha\in\Lambda(m,n)}\norm{c_{\alpha} w^\alpha}^s&=&\mu^{ms}\sup_{u\in\Bp}\sum_{\alpha\in\Lambda(m,n)}\norm{c_{\alpha} u^\alpha}^s\\[2mm]
&\leq&  \frac{n^{ms\left(\frac{1}{p}-\frac{1}{q}\right)}}{\left(K_m^s(\Bp,  X, \lambda)\right)^{ms}}\lambda \sup_{u\in\Bp}\norm{\sum_{\alpha\in\Lambda(m,n)}c_{\alpha} u^\alpha}^s\\[2mm]
&=&\frac{\lambda }{\left(n^{\frac{1}{q}-\frac{1}{p}}K_m^s(\Bp,  X, \lambda)\right)^{ms}} \norm{P}^s_{\mathcal{P}(^m \ell_p^n, X)}.\eeas
In view of (\ref{Defi3}), we obtain 
\bea\label{d1} K_m^s(\Bp,\Bq,  X, \lambda)\geq n^{\frac{1}{q}-\frac{1}{p}}K_m^s(\Bp,  X, \lambda).\eea
Using (\ref{d1}), \textrm{Lemma} \ref{lem1} and \textrm{Theorem \ref{Thm1}}, we obtain 
\beas K^s(B_{\ell^n_p},B_{\ell^n_q}, X, \lambda)&\geq& \left(\dfrac{\lambda-1}{2\lambda-1}\right)^{1/s}\inf\limits_{m\in \Bbb{N}}K^s_m(B_{\ell^n_p},B_{\ell^n_q}, X, \lambda)\\[2mm]
&\geq& \left(\dfrac{\lambda-1}{2\lambda-1}\right)^{1/s} n^{\frac{1}{q}-\frac{1}{p}} \inf\limits_{m\in \Bbb{N}} K_m^s(\Bp,  X, \lambda) \\[2mm]
&\geq & B(X)\left(\frac{\lambda-1}{2\lambda-1}\right)^{1/s}n^{\frac{1}{q}-\frac{1}{p}} \left(\dfrac{\log(n)}{n}\right)^{{\dfrac{1}{\min\{s,p,2\}}-\dfrac{1}{\min\{p,2\}}}}.
	\eeas
for some constant $B(X)>0$, depending on $X$.\\[2mm]
{\bf Case 2.} Consider $1<q<p\leq 2$. Let $P(z)=\sum_{{\bf j} \in\mathcal{J}(m,n)}c_{\bf j}z_{\bf j}\in \mathcal{P}(^m \ell^n_p,X)$ be an $m$-homogeneous polynomial and $u\in \Bq$. In view of \textrm{Lemma} \ref{lem7}, we obtain
\beas \sup_{u\in \Bq}\sum_{{\bf j}\in \mathcal{J}(m, n)} \norm{c_{\bf j} u_{\bf j}}^s &\leq& C^{ms}  \pi_1^s(I_X) m^s e^{s\left(1+\frac{m-1}{p}\right)} R_{p,q,s}^{ms}(n) \norm{P}_{\mathcal{P}(^m \ell_p^n, X)}^s,\eeas
where \beas R_{p,q,s}(n)=\left\{\begin{array}{lll}
\dfrac{n^{1/s-1/q}}{(\log (n))^{1/s-1/p}}
 & \text{for}\quad 1\leq s<q;\\[5mm]
1 & \text{for}\quad s\geq q.
\end{array}\right.
	 \eeas
In view of (\ref{Defi3}), we obtain 
\beas K_m^s(\Bp,\Bq,  X, \lambda)\geq \frac{\lambda^{1/ms}}{C\left(m \pi_1(I_X)\right)^{1/m}e^{\left(\frac{1}{m}+\frac{m-1}{mp}\right)}}\cdot\frac{1}{R_{p,q,s}(n)}.\eeas
Thus there exists a constant $E(X)$, depending on $X$, such that  
\beas \inf\limits_{m\in\Bbb{N}} K_m^s(\Bp,\Bq,  X, \lambda)\geq \left\{\begin{array}{lll} 
E(X) \dfrac{(\log (n))^{1/s-1/p}}{n^{1/s-1/q}}
 & \text{for}\quad 1\leq s<q;\\[5mm]
E(X) & \text{for}\quad s\geq q.
\end{array}\right.\eeas
In view of \textrm{Lemma} \ref{lem1}, we obtain
\beas K^s(B_{\ell^n_p},B_{\ell^n_q}, X, \lambda)&\geq&\left\{\begin{array}{lll} 
E(X) \left(\dfrac{\lambda-1}{2\lambda-1}\right)^{1/s}  \dfrac{(\log (n))^{1/s-1/p}}{n^{1/s-1/q}}
 & \text{for}\quad 1\leq s<q;\\[5mm]
E(X)\left(\dfrac{\lambda-1}{2\lambda-1}\right)^{1/s}   & \text{for}\quad s\geq q.
\end{array}\right.\eeas
\noindent\textbf{Case 3.}
Suppose that $p>2$, $1<q<p$ and $1/p+1/{\min\{s,2\}}-1/2\leq1/q$.
We show that the mixed Bohr radius is bounded below by a positive
constant independent of $n$. Let
\beas \frac{1}{q_0}=\frac{1}{p}+\frac{1}{2} \quad\text{and}\quad  \frac{1}{\rho}=\frac{1}{p}+\frac{1}{\min\{s,2\}}-\frac{1}{2}.\eeas
Thus, $q\leq\rho$. Since $q_0\leq p$, it follows from
\eqref{d4} that
\beas B_{\ell_{q_0}}\subseteq \ell_{q_0}\cap B_{\ell_p}\subseteq \text{dom}\;H_\infty(B_{\ell_p}).\eeas
In view of \textrm{Theorem B}, there is a constant $D>0$ such that for all $m$ and all $Q\in\mathcal{P}(^m \ell_p,\Bbb{C})$, we have 
\bea\label{d5} \sup_{v\in B_{\ell_{q_0}}}\,\,\sum_{|\alpha|=m}\abs{c_{\alpha}(Q) v^{\alpha}}\leq D^m \norm{Q}_{\mathcal{P}(^m \ell_p, \Bbb{C})}.
\eea
We may assume without loss of generality that $D\geq1$, since increasing $D$ preserves the estimate.
Let $\pi_n:\ell_p\to\ell_p^n$ be the coordinate projection defined by $\pi_n(u)=(u_1,\ldots,u_n)$, $u\in \ell_p$. 
We use the same notation for the coordinate projection from $\ell_q$ to $\ell_q^n$. 
Since projecting does not increase the norm and extending a finite vector by zeros preserves its norm, we have
\beas
\pi_n(B_{\ell_p})=B_{\ell_p^n} \qquad\text{and}\qquad\pi_n(B_{\ell_{q_0}})=B_{\ell_{q_0}^n}.\eeas
For $R\in\mathcal P({}^m\ell_p^n,\mathbb C)$, we define
\beas  \widetilde R(u):=(R\circ\pi_n)(u)=R(u_1,\ldots,u_n), \quad u\in\ell_p.\eeas
Then, $\widetilde R$ is a continuous $m$-homogeneous polynomial
on $\ell_p$. Furthermore, $\widetilde R$ depends only on the first $n$ coordinates, so its nonzero monomial coefficients are precisely those of $R$. Thus, we have
\beas 
\norm{\widetilde R}_{\mathcal P({}^m\ell_p,\mathbb C)}=\sup_{u\in B_{\ell_p}}\abs{\widetilde R(u)}=\sup_{z\in \pi_n(B_{\ell_p})}\abs{R(z)}=\sup_{z\in B_{\ell_p^n}}\abs{R(z)}=\norm{R}_{\mathcal P({}^m\ell_p^n,\mathbb C)}.
\eeas
Since $\widetilde R(u)=R(u_1,\ldots,u_n)$, its coefficients satisfy $c_{(\alpha,0,\ldots)}(\widetilde R)=c_\alpha(R)$, where $\alpha\in\mathbb N_0^n$
and all other coefficients are zero because $\widetilde R$ depends only on the first $n$ coordinates.
Consequently, for $u\in\ell_{q_0}$, we have 
\beas \sum_{\substack{\beta\in\mathbb N_0^{(\mathbb N)}\\|\beta|=m}}|c_\beta (\widetilde R)u^\beta|=\sum_{\substack{\alpha\in\mathbb N_0^n\\|\alpha|=m}}|c_\alpha(R)u_1^{\alpha_1}\cdots u_n^{\alpha_n}|=\sum_{\substack{\alpha\in\mathbb N_0^n\\|\alpha|=m}}|c_\alpha(R)(\pi_n(u))^\alpha|.\eeas
Taking the supremum over $u\in B_{\ell_{q_0}}$ and using $\pi_n(B_{\ell_{q_0}})=B_{\ell_{q_0}^n}$, we obtain
\beas 
\sup_{u\in B_{\ell_{q_0}}}\sum_{\substack{\beta\in\mathbb N_0^{(\mathbb N)}\\|\beta|=m}}|c_\beta (\widetilde R)u^\beta|=\sup_{z\in B_{\ell_{q_0}^n}}\sum_{\substack{\alpha\in\mathbb N_0^n\\|\alpha|=m}}|c_\alpha(R)z^\alpha|.\eeas
Applying the estimate \eqref{d5} to $\widetilde R$, we obtain 
\bea\label{d6}
\sup_{z\in B_{\ell_{q_0}^n}}\sum_{\substack{\alpha\in\mathbb N_0^n\\|\alpha|=m}}\abs{c_\alpha(R)z^\alpha}=
\sup_{u\in B_{\ell_{q_0}}}\sum_{\substack{\beta\in\mathbb N_0^{(\mathbb N)}\\|\beta|=m}}\abs{c_\beta (\widetilde R)u^\beta}\leq
D^m\norm{\widetilde R}_{\mathcal P({}^m\ell_p,\mathbb C)}=D^m\norm{R}_{\mathcal P({}^m\ell_p^n,\mathbb C)}
\eea
for all $R\in\mathcal P({}^m\ell_p^n,\mathbb C)$, where the constant $D$ is independent of both $n$ and $m$.
Fix $w\in\overline{\Bp}$. Since $R\in\mathcal P({}^m\ell_p^n,\mathbb{C})$, it follows that the composition $Q_w=R\circ D_w \in\mathcal P({}^m\ell_\infty^n,\mathbb C)$, where
$D_w:\ell_\infty^n\to\ell_p^n$ is a diagonal operator. Thus, we have
\beas
Q_w(z)=\sum_{|\alpha|=m}c_\alpha w^\alpha z^\alpha\quad\text{with}\quad \norm{Q_w}_{\mathcal{P}(^m \ell_\infty^n,\Bbb{C})}\leq\norm{R}_{\mathcal{P}(^m \ell_p^n,\Bbb{C})}.\eeas
Applying Parseval's identity to $Q_w$ on $\mathbb{T}^n$, we obtain
\bea\label{k6}
\sum_{|\alpha|=m}\abs{c_\alpha w^\alpha}^2=\int_{\mathbb T^n}|Q_w(\zeta)|^2\,d\sigma(\zeta)\leq\norm{Q_w}_{\mathcal{P}(^m \ell_\infty^n,\Bbb{C})}^2
\leq\norm{R}_{\mathcal{P}(^m \ell_p^n,\Bbb{C})}^2,\eea
where $d\sigma$ is normalized Haar measure. \\[2mm]
Suppose that $s=1$. Then, $q\leq \rho=q_0$ and \eqref{d6}
applies to every $u\in B_{\ell_q^n}$.\\[2mm]
Suppose that $s\geq2$. Then, $q\leq \rho=p$ and hence, any $w\in B_{\ell_q^n}$ also belongs to $B_{\ell_p^n}$.
Using \eqref{k6} and the monotonicity of the sequence norms, we obtain
\bea\label{k7}\left(\sum_{|\alpha|=m}\abs{c_\alpha w^\alpha}^s\right)^{1/s}\leq \left(\sum_{|\alpha|=m}\abs{c_\alpha w^\alpha}^2\right)^{1/2}\leq \norm{R}_{\mathcal{P}(^m \ell_p^n,\Bbb{C})},\eea
where $w\in\Bq$.\\[2mm]
Suppose that $1<s<2$. Since $1/q_0=1/p+1/2$ and
$1/\rho=1/p+1/s-1/2$, we have
\beas
\frac{2-s}{q_0}+\frac{2(s-1)}{p}=\frac{s}{p}+\frac{2-s}{2}=\frac{s}{\rho}.\eeas
Fix $u\in B_{\ell_q^n}$. Since $q\leq\rho$, we have $\norm{u}_\rho\leq\norm{u}_q<1$. Define
\beas v_j=|u_j|^{\rho/q_0}\quad\text{and}\quad 
w_j=\begin{cases}
|u_j|^{\rho/p},& p<\infty,\\
1,&p=\infty.
\end{cases}
\eeas
Then, $v\in B_{\ell_{q_0}^n}$, $w\in \overline{\Bp}$ and $|u_j|^s=v_j^{2-s}w_j^{2(s-1)}$ for $j=1,\ldots,n$.
From \eqref{d6}, \eqref{k6} and applying H\"older's inequality with conjugate exponents $1/(2-s)$ and $1/(s-1)$, we obtain
\beas
\sum_{|\alpha|=m}\abs{c_\alpha u^\alpha}^s=\sum_{|\alpha|=m}\abs{c_\alpha v^\alpha}^{2-s}\left(\abs{c_\alpha w^\alpha}^2\right)^{s-1}
&\leq&\left(\sum_{|\alpha|=m}|c_\alpha v^\alpha|\right)^{2-s}\left(\sum_{|\alpha|=m}|c_\alpha w^\alpha|^2\right)^{s-1}\nonumber\\[2mm]
&\leq& D^{m(2-s)}\norm{R}_{\mathcal{P}(^m \ell_p^n,\Bbb{C})}^s.\eeas
Taking the $s$-th root, and using $D\geq1$ and $0<(2-s)/s<1$,
we conclude that
\bea\label{k8} \left(\sum_{|\alpha|=m}\abs{c_\alpha u^\alpha}^s\right)^{1/s}\leq D^{m(2-s)/s}\norm{R}_{\mathcal{P}(^m \ell_p^n,\Bbb{C})}\leq D^m\norm{R}_{\mathcal{P}(^m \ell_p^n,\Bbb{C})}.\eea
Let $P(z)=\sum_{\alpha\in\Lambda(m,n)}c_{\alpha}z^{\alpha}\in \mathcal{P}(^m \ell^n_p,X)$ be an $m$-homogeneous polynomial and fix $u\in \Bq$. 
Since $X$ is finite-dimensional, it follows that $I_X$ is absolutely $s$-summing and $\pi_s(I_X)\leq\pi_1(I_X)$ for every $s\geq1$.
In view of \eqref{d2}, \eqref{d6}, \eqref{k7} and \eqref{k8}, we obtain 
\beas\left(\sum_{|\alpha|=m}\norm{c_\alpha(P) u^\alpha}_X^s\right)^{1/s}&\leq& \pi_1(I_X)\sup_{x^*\in B_{X^*}}\left(\sum_{|\alpha|=m}\abs{x^*\left(c_\alpha(P)u^\alpha\right)}^s\right)^{1/s}\\[2mm]
 &\leq &D^m \pi_1(I_X)\sup_{x^*\in B_{X^*}}\sup_{z\in B_{\ell_p^n}}\abs{x^*(P(z))}\\[2mm]
&=&D^{m}\pi_1(I_X)\norm{P}_{\mathcal{P}(^m \ell^n_p,X)}.
\eeas
Hence, we obtain
\beas\sup_{u\in \Bq}\sum_{|\alpha|=m}\norm{c_\alpha(P) u^\alpha}_X^s\leq D^{ms}\pi_1^s(I_X)\norm{P}_{\mathcal{P}(^m \ell^n_p,X)}^s.\eeas
Thus there exists a constant $E(X)$, depending on $X$, such that  
\beas \inf\limits_{m\in\Bbb{N}} K_m^s(\Bp,\Bq,  X, \lambda)\geq E(X)\quad\mbox{for all $1\leq s<\infty$.}\eeas
In view of \textrm{Lemma} \ref{lem1}, we obtain
\beas K^s(B_{\ell^n_p},B_{\ell^n_q}, X, \lambda)&\geq&E(X) \left(\dfrac{\lambda-1}{2\lambda-1}\right)^{1/s}\quad\mbox{for all $1\leq s<\infty$.}\eeas
\noindent\textbf{Case 4.}
Suppose that $p>2$, $1<q<p$ and $1/p+1/\min\{s,2\}-1/2>1/q$. If $s\geq2$, the strict inequality reduces to $p<q$, a range already covered by Case~1. Thus, for $q<p$, we have $1\leq s<2$. Consequently, we have 
\beas 
0<\frac{1}{q}-\frac{1}{p}<\frac{1}{s}-\frac{1}{2}=\frac{2-s}{2s},\quad\text{i.e.,}\quad \frac{1}{p}< \frac{1}{p}+\frac{s}{2-s}\left(\frac{1}{q}-\frac{1}{p}\right)<\frac{1}{p}+\frac{1}{2}<1.\eeas
Let
\beas
\frac1{q_1}=\frac{1}{p}+\frac{s}{2-s}\left(\frac{1}{q}-\frac{1}{p}\right).\eeas
Thus, we have $1<q_1<p$, $1/{q_1}<1/p+1/2$ and $(2-s)/{q_1}+2(s-1)/p=s/q$.
Due to the result of Galicer {\it et al.} \cite[Theorem~1.2, Case~4.4, page 793]{GMM2020}, for every $v\in B_{\ell_{q_1}^n}$, there is a constant $C_0>0$, independent
of $m$ and $n$, such that 
\begin{equation}\label{k9}
\sum_{|\alpha|=m}\abs{c_\alpha v^\alpha} \leq C_0^m \left(\frac{n^{1/p+1/2-1/q_1}}{\sqrt{\log n}}\right)^m \norm{Q}_{\mathcal{P}({}^m \ell_p^n,\Bbb{C})}
\end{equation}
holds for every scalar-valued $m$-homogeneous polynomial $Q(z)=\sum_{|\alpha|=m}c_\alpha z^\alpha$. We may assume without loss of generality that $C_0\geq1$.\\[2mm]
\indent If $s=1$, then $q_1=q$ and \eqref{k9} gives the required scalar coefficient estimate.
Suppose that $1<s<2$ and fix $u\in B_{\ell_q^n}$. Set
\beas
v_j=|u_j|^{q/q_1}\quad\text{and}\quad
w_j=
\begin{cases}
|u_j|^{q/p},& p<\infty,\\
1,& p=\infty.
\end{cases}
\eeas
Then, $v\in B_{\ell_{q_1}^n}$, 
$w\in \overline{B_{\ell_p^n}}$ and $|u_j|^s=v_j^{2-s}w_j^{2(s-1)}$ for $j=1,\ldots,n$.
From \eqref{k6}, \eqref{k9} and applying H\"older's inequality with conjugate exponents $1/(2-s)$ and $1/(s-1)$, we obtain
\beas
\sum_{|\alpha|=m}\abs{c_\alpha u^\alpha}^s
&\leq&\left(\sum_{|\alpha|=m}\abs{c_\alpha v^\alpha}\right)^{2-s}\left(\sum_{|\alpha|=m}\abs{c_\alpha w^\alpha}^2\right)^{s-1}\\[2mm]
&\leq& 
C_0^{m(2-s)} \left(\frac{n^{1/p+1/2-1/q_1}}{\sqrt{\log n}}\right)^{m(2-s)} \norm{Q}_{\mathcal{P}({}^m \ell_p^n,\Bbb{C})}^s
\eeas
Since
\beas
\frac{2-s}{s}\left(\frac{1}{p}+\frac{1}{2}-\frac{1}{q_1}\right)=\frac{1}{p}+\frac{1}{s}-\frac{1}{2}-\frac{1}{q},\eeas
taking the $s$-th root and using $C_0\geq1$, we conclude that
\beas
\left(\sum_{|\alpha|=m}|c_\alpha u^\alpha|^s\right)^{1/s}\leq C_0^m\left(\frac{n^{1/p+1/s-1/2-1/q}}{(\log n)^{1/s-1/2}}\right)^m
\norm{Q}_{\mathcal{P}({}^m \ell_p^n,\Bbb{C})}.
\eeas
Let $P(z)=\sum_{\alpha\in\Lambda(m,n)}c_{\alpha}z^{\alpha}\in \mathcal{P}(^m \ell^n_p,X)$ be an $m$-homogeneous polynomial and fix $u\in \Bq$. 
Applying the scalar estimate
to $x^*\circ P$ for each $x^*\in B_{X^*}$ and using \eqref{d2}, we obtain
\beas\left(\sum_{|\alpha|=m}\norm{c_\alpha(P) u^\alpha}_X^s\right)^{1/s}&\leq& \pi_1(I_X)\sup_{x^*\in B_{X^*}}\left(\sum_{|\alpha|=m}\abs{x^*\left(c_\alpha(P)u^\alpha\right)}^s\right)^{1/s}\\[2mm]
 &\leq &\pi_1(I_X) C_0^m \left(\frac{n^{1/p+1/s-1/2-1/q}}{(\log n)^{1/s-1/2}}\right)^m\sup_{x^*\in B_{X^*}}\sup_{z\in B_{\ell_p^n}}\abs{x^*(P(z))}\\[2mm]
&=&\pi_1(I_X) C_0^m \left(\frac{n^{1/p+1/s-1/2-1/q}}{(\log n)^{1/s-1/2}}\right)^m\norm{P}_{\mathcal{P}(^m \ell^n_p,X)}.
\eeas
Therefore, 
\beas\sup_{u\in B_{\ell_q^n}}
\sum_{|\alpha|=m}\norm{c_\alpha u^\alpha}_X^s \leq\pi_1^s(I_X) C_0^{ms} \left(\frac{n^{1/p+1/s-1/2-1/q}}{(\log n)^{1/s-1/2}}\right)^{ms}
\norm{P}_{\mathcal{P}(^m \ell^n_p,X)}^s.
\eeas
Thus there exists a constant $F(X)$, depending on $X$, such that  
\beas \inf\limits_{m\in\Bbb{N}} K_m^s(\Bp,\Bq,  X, \lambda)\geq F(X)\frac{(\log n)^{1/s-1/2}}{n^{1/p+1/s-1/2-1/q}}\quad\mbox{for all $1\leq s<2$.}\eeas
In view of \textrm{Lemma} \ref{lem1}, we obtain
\beas K^s(B_{\ell^n_p},B_{\ell^n_q}, X, \lambda)&\geq&F(X) \left(\dfrac{\lambda-1}{2\lambda-1}\right)^{1/s}\frac{(\log n)^{1/s-1/2}}{n^{1/p+1/s-1/2-1/q}}\quad\mbox{for all $1\leq s<2$.}\eeas
{\bf Case 5.} Consider $q=1$. Let $f(z)=\sum_{\alpha\in \Bbb{N}^n_{0}}c_{\alpha}z^{\alpha}$ be an arbitrary holomorphic function on $B_{\ell^n_{p}}$ with values in $X$ and $u\in K^s(B_{\ell_1^n},  X, \lambda)\cdot B_{\ell_1^n}$. Then by the definition, we have    
	\beas	\sup_{u\in K^s(B_{\ell_1^n},  X, \lambda)\cdot B_{\ell_1^n}}\,\,\sum_{\alpha\in \Bbb{N}^n_{0}}\norm{c_{\alpha} u^{\alpha}}^{s}\leq \lambda\sup_{u\in B_{\ell^n_{1}}}\norm{\sum_{\alpha\in \Bbb{N}^n_{0}}c_{\alpha}u^{\alpha}}^s=\lambda \norm{f}_{B_{\ell^n_{1}}}^s\leq \lambda \norm{f}_{B_{\ell^n_{p}}}^s.\eeas
In view of Definition \ref{Defi1} and \textrm{Theorem \ref{Thm1}}, we obtain
\beas K^s(\Bp, B_{\ell_1^n},  X, \lambda)\geq K^s(B_{\ell_1^n},  X, \lambda)\geq B(X)\left(\frac{\lambda-1}{2\lambda-1}\right)^{1/s}\eeas
for some constant $B(X)>0$, depending on $X$, and $1\leq p\leq \infty$.\\[2mm]
For the upper bound, let $n\geq2$. Let $\pi_2:\ell_p^n\to\ell_p^2$ be the coordinate projection defined by $\pi_2(u)=(u_1,u_2)$, $u\in \ell_p^n$.  Since coordinate projection does not increase the $\ell_p$-norm and every point of $B_{\ell_p^2}$ can be extended by zeros, we have
\beas
\pi_2(B_{\ell_p^n})=B_{\ell_p^2}\quad\text{and}\quad \pi_2(rB_{\ell_1^n})=rB_{\ell_1^2}\quad\text{for}\quad r>0.
\eeas
Given a bounded holomorphic function $g:\ell_p^2\to X$, we define $f(z)=(g\circ\pi_2)(z)=g(z_1,z_2)$, $z\in\ell_p^n$. 
Then, 
\beas \sup_{z\in B_{\ell_p^n}}\norm{f(z)}_X=\sup_{u\in \pi_2(B_{\ell_p^n})}\norm{g(u)}_X=\sup_{u\in B_{\ell_p^2}}\norm{g(u)}_X\eeas 
and $c_{(\alpha,0,\ldots,0)}(f)=c_\alpha(g)$ for $\alpha\in\mathbb N_0^2$, with all other coefficients equal to zero.
Let $z\in K^s(B_{\ell_p^n},B_{\ell_1^n},X,\lambda)\cdot B_{\ell_1^n}$. Then by the definition, we have    
	\beas	\sup_{z\in K^s(B_{\ell_p^n},B_{\ell_1^n},X,\lambda)\cdot B_{\ell_1^2}}\,\,\sum_{\alpha\in \Bbb{N}^2_{0}}\norm{c_{\alpha}(g) z^{\alpha}}^{s}
	&=&\sup_{z\in K^s(B_{\ell_p^n},B_{\ell_1^n},X,\lambda)\cdot B_{\ell_1^n}}\,\,\sum_{\beta\in \Bbb{N}^n_{0}}\norm{c_{\beta}(f) z^{\beta}}^{s}\\[2mm]
	&\leq& \lambda\sup_{z\in B_{\ell^n_{p}}}\norm{\sum_{\beta\in \Bbb{N}^n_{0}}c_{\beta}(f) z^{\beta}}^s\\[2mm]
	&=&\lambda\sup_{z\in B_{\ell^2_{p}}}\norm{\sum_{\alpha\in \Bbb{N}^2_{0}}c_{\alpha}(g) z^{\alpha}}^s\eeas
In view of Definition \ref{Defi1}, Lemma~\ref{lem5}, and \textrm{Theorems \ref{Thm1}} and \ref{thm:sharp-arithmetic}, we obtain
\beas K^s(B_{\ell_p^n},B_{\ell_1^n},X,\lambda) \leq K^s(B_{\ell_p^2},B_{\ell_1^2},X,\lambda)\leq 2A^s(B_{\ell_p^2},X,\lambda)\leq C_{p,s,\lambda},
\eeas
where $C_{p,s,\lambda}$ is independent of $n$.
This completes the proof.
\end{proof}
\begin{rem}
For $s=1$ in \textrm{Theorem} \ref{Thm2}, we obtain the exact asymptotic estimate of $K(\Bp, \Bq,X,\lambda)$ as in \cite[Theorem 3.2]{KP2026}.
\end{rem}
\section{Declarations}
\noindent{\bf Acknowledgment:} The authors would like to express their sincerest gratitude to the referee for careful reading of the manuscript and many valuable suggestions, 
which greatly helped to improve the clarity of the exposition in this manuscript. The research of the first named author is supported by NBHM Research Grant (No. 02011/19/2025/NBHM (R.P.)/R\&D II/9461), DAE, Govt. of India. \\[1mm]
{\bf Conflict of Interest:} The authors declare that there are no conflicts of interest regarding the publication of this paper.\\[1mm]
{\bf Availability of data and materials:} Not applicable.\\[1mm]
{\bf Authors' contributions:} All authors contributed equally to the investigation of the problem, and all authors have read and approved the final manuscript.

\end{document}